\documentclass{article}

\usepackage[english]{babel}

\usepackage[letterpaper,top=2cm,bottom=2cm,left=3cm,right=3cm,marginparwidth=1.75cm]{geometry}

\usepackage{authblk}

\usepackage{enumitem}

\usepackage{appendix}

\usepackage{graphicx}
\usepackage{color}
\usepackage{tikz, tikz-3dplot}
\usepackage{caption, subcaption}
\usetikzlibrary{positioning,math,quotes,angles}

\usepackage{amsmath,amsfonts,amsthm,bm}
\numberwithin{equation}{section}
\usepackage{thmtools}

\theoremstyle{plain}
\newtheorem{dfn}{Definition}[section]
\newtheorem*{dfn*}{Definition}
\newtheorem{thm}[dfn]{Theorem}
\newtheorem*{thm*}{Theorem}
\newtheorem{lem}[dfn]{Lemma}
\newtheorem*{lem*}{Lemma}
\newtheorem{cor}[dfn]{Corollary}
\newtheorem*{cor*}{Corollary}
\newtheorem{prop}[dfn]{Proposition}
\newtheorem*{prop*}{Proposition}
\newtheorem{rem}[dfn]{Remark}
\newtheorem*{rem*}{Remark}

\title{Existence of Spatial Relative Choreographies\\ via the Mountain Pass Theorem}
\author{Shu Sakaguchi\thanks{E-mail: sakaguchi@amp.i.kyoto-u.ac.jp}}
\affil{Department of Applied Mathematics and Physics, Graduate School of Informatics, Kyoto University, Yoshida-honmachi, Sakyo-ku, Kyoto, 606-8501, Japan}
\date{}
\begin{document}
\maketitle

\begin{abstract}
In the $N$-body problem, a choreography is a periodic solution in which all bodies move along a single loop.
A solution that is choreographic in a rotating frame is called a relative choreography.
We study relative choreographies in the spatial Newtonian $N$-body problem with equal masses using the mountain pass theorem. 
We first characterize the local minimality of circular solutions corresponding to rotating regular $N$-gons and establish mountain-pass geometry between circular solutions with consecutive winding numbers.
For every odd $N\geq 3$ and suitable angular velocities, we prove the existence of a nontrivial generalized relative choreography, possibly with collisions.
We also show that the resulting solutions have at most one binary collision in a fundamental time interval.
To exclude collisions, we develop a mountain-pass version of the level estimate.
We construct an explicit test path in the function space to obtain an upper bound for the mountain-pass level and compare it with lower bounds for the action of colliding loops. 
In this way, we establish the existence of collision-free relative choreographies for $N=3$ and $N=5$. 
The three-body result is obtained analytically, while the five-body result relies on validated numerical estimates.
Finally, numerical computations suggest that, at the angular velocity $\omega=N/2$, figure-eight solutions for odd $N$ arise as mountain-pass solutions.
\end{abstract}

\section{Introduction}

The $N$-body problem concerns the motion of $N$ bodies interacting through Newtonian gravitational forces.
In 2000, Chenciner and Montgomery \cite{ChencinerMontgomery00} proved the existence of the celebrated figure-eight solution to the planar three-body problem with equal masses by minimizing the action functional under suitable symmetry constraints.
Since this remarkable result, a variety of periodic and quasi-periodic solutions have been discovered by variational methods.

In the figure-eight solution, three masses travel on a single loop.
Such solutions are called (simple) choreographies.
A simple example is the rotating $N$-gon, in which $N$ bodies always form a regular $N$-gon and rotate around the center of mass.
Many choreographies were discovered numerically \cite{Simo00, ChencinerGerverMontgomerySimo02}.
Variational existence proofs of choreographies can be found in \cite{Shibayama14, Yu17}.

A major difficulty in variational approaches to the Newtonian $N$-body problem is the possible occurrence of collisions, since curves with collisions may have finite action.
Two widely used methods for excluding collisions in minimizers are local deformation arguments and level estimates.
In the local deformation approach, one assumes that a minimizer has a collision and constructs an admissible local deformation that strictly decreases the action.
Such deformations can be obtained by analyzing the asymptotic behavior near collisions or by averaging suitable perturbations, as in Marchal's theorem and its extensions (see, e.g., \cite{Marchal02, Chenciner02, FerrarioTerracini04, Chen06, Yu17}).
In the level-estimate approach, one derives a lower bound for the action of curves with collisions in the admissible class and constructs a collision-free test curve whose action is strictly below this bound.
This implies that any minimizer in the admissible class must be collision-free (see, e.g., \cite{ChencinerMontgomery00, Chen01, Chen03}).
Further collision-exclusion arguments using the scaling technique (\cite{Tanaka93}, \cite{Tanaka94}) can be found in \cite{Shibayama14}.

Direct minimization under the simple choreography constraint does not always yield nontrivial solutions.
Barutello and Terracini \cite{BarutelloTerracini04} showed that, under the simple choreography constraint, the action functional may attain its global minimum at a circular solution corresponding to a rotating regular $N$-gon. 
This motivates the search for saddle critical points of the action functional through minimax methods.

In this paper, we apply the mountain pass theorem to the spatial Newtonian $N$-body problem. We prove the existence of nontrivial generalized relative choreographies by the mountain-pass theorem and establish collision-freeness of some of the resulting solutions by developing a mountain-pass version of the level-estimate method.
The key idea is to compare an upper bound for the mountain-pass level with a lower bound for the action of colliding loops. 
To the best of our knowledge, this approach has not previously been applied to exclude collisions in mountain-pass solutions of the Newtonian $N$-body problem.

For general background on minimax methods and their applications to Lagrangian and Hamiltonian systems, we refer to \cite{AmbrosettiCotiZelati93, Rabinowitz86} and the references therein.\\

We consider the spatial Newtonian $N$-body problem with equal masses:
\begin{equation}\label{eq:inertial}
    \ddot{x}_j = \frac{\partial V}{\partial x_j}(x_1,\cdots,x_N),\qquad x_j\in \mathbb{R}^3,\qquad j = 1, \cdots, N,
\end{equation}
where
\begin{equation*}
    V(x_1,\cdots, x_N) = \sum_{j<k} \frac{1}{|x_j - x_k|}. 
\end{equation*}

We introduce a rotating coordinate system with angular velocity $(0,0,-\omega)$ and denote the position of the $j$-th body in this frame by $q_j(t)$. 
Thus,
\begin{equation*}
    q_j(t) = R_z(\omega t) x_j(t), \qquad j=1, \cdots,N
\end{equation*}
where
\begin{equation*}
    R_z(\omega t ) = \begin{pmatrix}
        \cos \omega t &-\sin \omega t & 0\\
        \sin \omega t & \cos \omega t & 0\\
        0 & 0 & 1
    \end{pmatrix}.
\end{equation*}
The equations of motion in the rotating frame become
\begin{equation}\label{eq:rotating}
    \ddot{q}_j = 2\omega \mathbb{J} \dot{q}_j - \omega^2 \mathbb{J}^2 q_j + \frac{\partial V}{\partial q_j}(q_1,\cdots,q_N),\qquad j = 1,\cdots,N,
\end{equation}
where
\begin{equation*}
    \mathbb{J} = \begin{pmatrix}
        0 & -1 & 0\\
        1 & 0 & 0\\
        0 & 0 & 0
    \end{pmatrix}.
\end{equation*}
We seek $2\pi$-periodic solutions of \eqref{eq:rotating} satisfying the choreography constraint, that is, solutions in which all masses travel on the same closed curve with equal time shifts in the rotating frame.
The equations are 
\begin{equation}\label{eq:solution}
    \begin{split}
    &\ddot{q}_j = 2 \omega \mathbb{J} \dot{q}_j - \omega^2 \mathbb{J}^2 q_j + \frac{\partial V}{\partial q_j}(q_1,\cdots,q_N),\\
    &q_j(t + 2 \pi) = q_j(t), \qquad \forall t \in \mathbb{R}\\
    &
    q_j(t) = q_k(t + (j-k)\tau),\qquad j,k=1,\cdots,N
    \end{split}
\end{equation}
where $\tau=2\pi/N$.\\

We now formulate the variational problem.
Let $\mathcal{Q}$ be the configuration space with the center of mass fixed at the origin, and let $\Delta$ and $\hat{\mathcal{Q}}$ denote the collision set and the collision-free configuration space respectively:
\begin{align*}
    \mathcal{Q}
    &:= \left\{
        Q=(q_1,\ldots,q_N)\in\mathbb{R}^{3N}
        \ \Big|\
        \sum_{j=1}^N q_j=0
    \right\},\\
    \Delta_{jk}
    &:= \{Q\in\mathcal{Q}\mid q_j=q_k\},
    \qquad
    \Delta:=\bigcup_{j<k}\Delta_{jk},\\
    \hat{\mathcal{Q}}
    &:=\mathcal{Q}\setminus\Delta.
\end{align*}
The action functional associated with \eqref{eq:rotating} is given by
\begin{equation*}
    \int_0^{2\pi}
    \left(
        \frac12\sum_{j=1}^N
        |\dot q_j(t)-\omega\mathbb{J}q_j(t)|^2
        +\sum_{j<k}\frac{1}{|q_j(t)-q_k(t)|}
    \right)\,dt.
\end{equation*}
Its critical points on
the Sobolev space $H^1(\mathbb{R}/2\pi\mathbb{Z},\hat{\mathcal{Q}})$
correspond to collision-free $2\pi$-periodic solutions of \eqref{eq:rotating} with center of mass at the origin.

Since we seek relative choreographies, we restrict the action functional to the space of loops satisfying the choreography constraint.
By Palais' principle of symmetric criticality \cite{Palais79}, critical points of the restricted action functional are also critical points of the full action functional.

We thus consider the reduced action functional
\begin{equation}\label{eq:action-func}
    \mathcal{A}_\omega(q)
    =\mathcal{K}_\omega(q)+\mathcal{U}(q),
\end{equation}
where
\begin{align*}
    \mathcal{K}_\omega(q) &= \frac12\int_0^{2\pi} |\dot q(t)-\omega\mathbb{J}q(t)|^2\,dt\\
    &=\frac12\int_0^{2\pi} \left( |\dot q|^2 - 2\omega(x\dot y-y\dot x) + \omega^2(x^2+y^2) \right)\,dt,\\
    \mathcal{U}(q) &=\frac12\sum_{j=1}^{N-1} \int_0^{2\pi} \frac{dt}{|q(t)-q(t+j\tau)|},
\end{align*}
where $q(t)=(x(t),y(t),z(t))$.

The functional $\mathcal{A}_\omega$ is defined on
\begin{equation}\label{eq:noncol-loop-sp}
    \hat{\mathcal{H}} :=\left\{ q \in H^1(\mathbb{R}/2\pi\mathbb{Z},\mathbb{R}^3) \ \Bigg|\
        \begin{aligned}
            &\sum_{j=0}^{N-1}q(t+j\tau)=0,\\
            &q(t)\neq q(t+j\tau)
              \quad (j=1,\ldots,N-1)
        \end{aligned}
        \quad\forall t\in\mathbb{R}/2\pi\mathbb{Z}
    \right\},
\end{equation}
which is an open subset of
\begin{equation}\label{eq:loop-sp}
    \mathcal{H} :=\left\{ q\in H^1(\mathbb{R}/2\pi\mathbb{Z},\mathbb{R}^3) \ \Bigg|\ \sum_{j=0}^{N-1}q(t+j\tau)=0 \quad\forall t\in\mathbb{R}/2\pi\mathbb{Z} \right\}.
\end{equation}
Here, $H^1(\mathbb{R}/2\pi\mathbb{Z},\mathbb{R}^3)$ denotes the Sobolev space equipped with the norm
\begin{equation*}
    \|q\|_{H^1}:=\left( \int_0^{2\pi} (|q(t)|^2+|\dot q(t)|^2)\,dt \right)^{1/2}.
\end{equation*}
We note that $\mathcal{A}_\omega$ is $1/N$ times the original action functional restricted to the choreography constraint.
Since multiplication by a positive constant does not change the critical points, this normalization does not affect our variational problem.

Since the rotating regular $N$-gon is a trivial solution to \eqref{eq:rotating}, we have to seek another critical point of the action functional \eqref{eq:action-func}.

It suffices to consider $\omega\in(0,N)$.
Indeed, suppose that $\omega=\bar{\omega}+lN$, where $\bar{\omega} \in (0,N)$ and $l\in\mathbb{Z}$. 
For any $q\in\hat{\mathcal{H}}$, define
\begin{equation*}
    \bar{q}(t)=e^{-lNt\mathbb{J}}q(t).
\end{equation*}
Then $\bar{q}\in\hat{\mathcal{H}}$ and
\begin{equation*}
\mathcal{A}_\omega(q)=\mathcal{A}_{\bar{\omega}}(\bar{q}).
\end{equation*}

Barutello and Terracini \cite{BarutelloTerracini04} studied the global minimizers of the action functional $\mathcal{A}_\omega$ on $\hat{\mathcal{H}}$. In particular, they established the following results.

\begin{prop}{\cite[Proposition 4]{BarutelloTerracini04}}\label{prop:coercivity}
    If $\omega\notin\mathbb{Z}$, then $\mathcal{A}_\omega$ is coercive on $\hat{\mathcal{H}}$.
\end{prop}

\begin{thm}{\cite[Theorem 3]{BarutelloTerracini04}}
    Suppose that $N$ and $k$ are coprime. 
    Then there exists $\varepsilon=\varepsilon(N,k)>0$ such that, for every $\omega\in(k-\varepsilon,k+\varepsilon)\setminus\{k\}$, the global minimum of $\mathcal{A}_\omega$ is attained by a circular trajectory with winding number $k$, lying in the rotating plane and having a radius depending on $N$ and $\omega$.
\end{thm}

Under the choreography constraint, such a circular trajectory with winding number $k$ corresponds to a uniformly rotating regular $N$-gon with minimal period $2\pi/k$. 
Moreover, Barutello and Terracini remarked that, for $4\leq N\leq 9$ and $k$ coprime to $N$, $\varepsilon(N,k)=1/2$, that is, the global minimum is attained by a circular trajectory with winding number $k$ whenever $\omega\in(k-1/2,k+1/2)\setminus\{k\}$.

Since the action functional $\mathcal{A}_\omega$ is invariant under time translations, each circular solution has a one-dimensional degeneracy corresponding to the $S^1$-action $q(t)\mapsto q(t+s)$. Throughout the paper, we identify solutions that differ by a time translation and consider local minimality modulo this $\mathbb{S}^1$-symmetry.

To establish the mountain-pass geometry, we investigate the local minimality of circular solutions corresponding to uniformly rotating regular $N$-gons.

\begin{lem}\label{lem:local-min}
    Suppose that $l\in\{1,\ldots,N-1\}$ is coprime to $N$ and $\omega\notin\mathbb{Z}$.
    Then the circular solution with winding number $l$ is a strict local minimizer of $\mathcal{A}_\omega$ on $\hat{\mathcal{H}}$ modulo rotations if
    \begin{equation}\label{eq:local-min}
        \frac{(\omega-l)^2}{S_N} \sum_{j=1}^{N-1} \frac{\sin^2\frac{j\tau}{2}} {2|\sin \frac{lj\tau}{2}|^3}<1,
    \end{equation}
    where
    \begin{equation*}
        S_N =\sum_{j=1}^{N-1}\frac{1}{|1-e^{ij\tau}|} = \sum_{j=1}^{N-1}\frac{1}{2\left| \sin \frac{j\tau}{2}\right|} =\sum_{j=1}^{N-1}\frac{1}{2\left|\sin \frac{j\pi}{N}\right|}.
    \end{equation*}
    Here, $i$ denotes the imaginary unit.
\end{lem}

Since $l$ is coprime to $N$, H\"older's inequality yields
\begin{align*}
    S_N &= \frac12 \sum_{j=1}^{N-1} \frac{1}{|\sin \frac{lj\tau}{2}|}
    = \sum_{j=1}^{N-1} \left(\frac{|\sin \frac{j\tau}{2}|^2}{2|\sin \frac{lj\tau}{2}|^3}\right)^{1/3}\left(\frac{1}{2|\sin\frac{j\tau}{2}|}\right)^{2/3}\\
    &\leq \left( \sum_{j=1}^{N-1} \frac{|\sin \frac{j\tau}{2}|^2}{2|\sin \frac{lj\tau}{2}|^3}\right)^{1/3} \left(\sum_{j=1}^{N-1}\frac{1}{2|\sin\frac{j\tau}{2}|}\right)^{2/3} = \left( \sum_{j=1}^{N-1} \frac{|\sin \frac{j\tau}{2}|^2}{2|\sin \frac{lj\tau}{2}|^3}\right)^{1/3}S_N^{2/3}.
\end{align*}
Thus, 
\begin{align*}
    \frac{1}{S_N} \sum_{j=1}^{N-1} \frac{\sin^2\frac{j\tau}{2}} {2|\sin \frac{lj\tau}{2}|^3}\geq 1,
\end{align*}
which implies that $|\omega-l|<1$ is a necessary
condition for \eqref{eq:local-min} to hold.

\begin{cor}\label{cor:loc-min-N3}
    For any $N\geq 3$ and $k\in\{1,N-1\}$, the circular solution with winding number $k$ is a local minimizer of $\mathcal{A}_\omega$  if
    \begin{equation*}
        0<|\omega-k|<1.
    \end{equation*}
\end{cor}

\begin{cor}\label{cor:loc-min-N5}
    For $N=5$ and $k\in\{1,\ldots,4\}$, the circular solution with winding number $k$ is a local minimizer of $\mathcal{A}_\omega$ if
    \begin{align*}
        &0<|\omega-k|<1,
        && k=1,4,\\
        &0<|\omega-k|<
        \sqrt{\frac{4+\sqrt{5}}{11}}
        \approx 0.75293776,
        && k=2,3.
    \end{align*}
\end{cor}

The preceding two corollaries follow directly from Lemma \ref{lem:local-min}.

\begin{cor}\label{cor:half-angular}
    For every odd integer $N\geq 3$, the circular solutions with winding numbers $k=(N\pm1)/2$ are local minimizers of $\mathcal{A}_\omega$ when $\omega=N/2$.
\end{cor}

The proofs of Lemma \ref{lem:local-min} and Corollary \ref{cor:half-angular} are given in Appendix \ref{sec:lem-proof}.

Arioli, Barutello, and Terracini \cite{ArioliBarutelloTerracini06} established the existence of a branch of mountain-pass-type solutions for the choreographical three-body problem by a computer-assisted proof.

We extend the variational existence framework to the spatial $N$-body problem for arbitrary odd $N$.

\begin{thm}
\label{thm:main-generalilzed}
    Let $N\geq3$ be odd and $k\in\{1,\ldots,N-2\}$.
    Suppose that both $k$ and $k+1$ are coprime to $N$, and that $\omega\in(0,N)$ satisfies \eqref{eq:local-min} for both $l=k$ and $l=k+1$.
    Then there exists a $2\pi$ periodic generalized solution of \eqref{eq:rotating} distinct from circular solutions.
    Moreover, the solution has at most one binary collision in a fundamental time interval of length $\tau=2\pi/N$.
\end{thm}

The solution in Theorem 1.7 is obtained as a weak limit of mountain-pass critical points of the strong-force modified action functional.
The definition of a generalized solution is given in Section \ref{sec:generalized-solution}.

\begin{rem}
    The bound on the number of binary collisions in Theorem \ref{thm:main-generalilzed} does not exclude collisions involving three or more bodies.
    The theorem does not provide a bound on the number of such multiple collisions.
\end{rem}

For $N=3$ and $N=5$, we obtain the following collision-exclusion results.

\begin{thm}
\label{thm:main-N3}
    Let $N=3$ and 
    \begin{equation*}
    \frac{30 - 3\sqrt{10}}{20} (= 1.02565\cdots) < \omega <  \frac{30 + 3\sqrt{10} }{20} (= 1.97434\cdots).
    \end{equation*}
    Then, the solution obtained in Theorem \ref{thm:main-generalilzed} has no collision.
\end{thm}

\begin{thm}\label{thm:main-N5}
    Let $N=5$. 
    There exist $\varepsilon_1,\varepsilon_2>0$ such that for $\omega \in (1.5-\varepsilon_1, 1.5+\varepsilon_1) \cup (2.5-\varepsilon_2,2.5+\varepsilon_2) \cup(3.5-\varepsilon_1, 3.5+\varepsilon_1)$ the solution obtained in Theorem \ref{thm:main-generalilzed} has no collision.
\end{thm}

Unlike the computer-assisted approach in \cite{ArioliBarutelloTerracini06}, our collision-exclusion argument is based on a direct comparison between an upper bound for the mountain-pass level and a lower bound for the action of colliding loops.
This yields a purely analytical existence proof of collision-free mountain-pass critical points in the three-body problem.
In the proof of Theorem \ref{thm:main-N5}, validated numerical computations are used solely to estimate the mountain-pass level, owing to the difficulty of analytically estimating the elliptic integrals arising
in the potential term.

This paper is organized as follows.
In Section \ref{sec:generalized-solution}, we prove Theorem \ref{thm:main-generalilzed}.
In Section \ref{sec:minimax-estimate}, we construct explicit test paths and derive upper bounds for the mountain-pass level, first for general $N$ and then for $N=3,5$.
In Section \ref{sec:collision-estimate}, we establish lower bounds for the action of colliding loops.
By comparing these bounds with the mountain-pass upper bounds, we prove
Theorems \ref{thm:main-N3} and \ref{thm:main-N5}.
Finally, in Section \ref{sec:numerics}, we present and discuss numerical results.
Our computations suggest that figure-eight-shaped choreographies arise
as mountain-pass solutions for the odd values of $N$ investigated.

\section{Generalized Solution}\label{sec:generalized-solution}

\subsection{Preliminaries}

We recall several definitions and a version of the mountain-pass theorem used in our variational arguments.
For further details, see \cite{Hofer85, LazerSolimini88, Ghoussoub93, ArioliBarutelloTerracini06}.

Let $E$ be a real Hilbert space, $U \subset E$ a nonempty open subset, and $f \in C^2(U, \mathbb{R})$.

\begin{dfn}
    Let $c\in\mathbb{R}$.
    A sequence $(u_m)_{m=1}^\infty\subset U$ is called a Palais--Smale sequence at level $c$ if
    \begin{equation*}
        f(u_m)\to c,
        \qquad
        \|Df(u_m)\|_{E^*}\to0
        \qquad\text{as} \qquad m\to\infty.
    \end{equation*}
    We say that $f$ satisfies the
    Palais--Smale condition at level $c$ in $U$,
    denoted by $(PS)_{c,U}$, if every such
    sequence has a subsequence converging
    strongly in $E$ to a point $u_0 \in U$.
\end{dfn}

\begin{dfn}
    Let $u_0\in U$ be a critical point of $f$.
    The Morse index $m^-(u_0,f)$ of $u_0$ is defined by
    \begin{equation*}
        m^-(u_0,f) := \sup\left\{ \dim V \ \middle|\ V \subset E \text{ is a linear subspace on which $D^2f(u_0)$ is negative definite} \right\}.
    \end{equation*}
    In particular, $m^-(u_0,f)=0$ if
    $D^2f(u_0)$ has no negative directions.
\end{dfn}

\begin{thm}\label{thm:mountain-pass}
    Suppose that $x_1,x_2\in U$ and that
    the path class
    \begin{equation*}
        \Gamma_{x_1,x_2} := \left\{ \gamma\in C([0,1],U) \mid \gamma(0)=x_1,\ \gamma(1)=x_2 \right\}
    \end{equation*}
    is nonempty.
    Define the minimax level
    \begin{equation*}
        c := \inf_{\gamma\in\Gamma_{x_1,x_2}} \max_{s\in[0,1]}f(\gamma(s)),
    \end{equation*}
    and assume that
    \begin{equation*}
        c>\max\{f(x_1),f(x_2)\}.
    \end{equation*}
    Suppose that $f$ satisfies $(PS)_{c,U}$
    and, if $U\neq E$, that
    \begin{equation*}
        \liminf_{\substack{ u \in U\\ \operatorname{dist}(u,\partial U)\to0 }} f(u)>c.
    \end{equation*}
    Then there exists a critical point $u_0\in U$ at level $c$.
    Moreover, if the operator associated with $D^2f(u)$ is Fredholm at every critical point $u\in U$ at level $c$, then there exists such a critical point $u_0$ with
    \begin{equation*}
        m^-(u_0,f)\leq1.
    \end{equation*}
\end{thm}

For each $u\in U$, we identify the Hessian
$D^2f(u)$, via the Riesz representation theorem,
with the unique bounded self-adjoint operator
$A_u:E\to E$ satisfying
\begin{equation*}
    D^2f(u)[v,w]
    =\langle A_uv,w\rangle_E,
    \qquad v,w\in E.
\end{equation*}
The Fredholm assumption in
Theorem \ref{thm:mountain-pass}
refers to this operator $A_u$.

\subsection{Variational problem with strong force}

To prove the existence of generalized solutions, we introduce the action functional with a strong-force modification (see \cite{Gordon75, BahriRabinowitz89, Tanaka93, Tanaka94}). 

Throughout this section, we assume that $N\geq3$ is odd and $\omega \in (0,N) \setminus \{1, \cdots, N-1\}$.
For $l\in\{1,\ldots,N-1\}$ coprime to $N$, let $L_l$ denote the $SO(2)$-orbit of the circular
solution with minimal period $2\pi/l$.
Here, $SO(2)$ acts by rotations about the $z$-axis.
For a circular solution, this action generates
the same orbit as time translations.

For $\varepsilon \geq 0$, define
\begin{equation}\label{eq:action-func-sf}
    \mathcal{A}_\omega^\varepsilon(q)
    :=\mathcal{K}_\omega(q)+\mathcal{U}^\varepsilon(q),
\end{equation}
where
\begin{equation*}
    \mathcal{U}^\varepsilon(q) :=\frac12\sum_{j=1}^{N-1} \int_0^{2\pi} \left( \frac{1}{|q(t)-q(t+j\tau)|} + \frac{\varepsilon}{|q(t)-q(t+j\tau)|^2} \right)\,dt.
\end{equation*}
In particular,
\begin{equation*}
    \mathcal{A}_\omega^0=\mathcal{A}_\omega.
\end{equation*}

For later use, we prove the following lemma regarding the norm.

\begin{lem}\label{lem:norm-equivalence}
    Suppose that $\omega\notin\mathbb{Z}$.
    Then
    \begin{equation*}
        \|q\|_\omega :=\left( \int_0^{2\pi} |\dot q-\omega\mathbb{J}q|^2\,dt \right)^{1/2}
    \end{equation*}
    defines a norm on $\mathcal{H}$ equivalent to the standard norm.
\end{lem}

\begin{proof}
    Identifying the $xy$-plane with $\mathbb{C}$, write $q=(u,z)$.
    We expand $q$ in a Fourier series.
    The center-of-mass constraint implies that
    \begin{equation*}
        u(t) = \sum_{l\in\mathbb{Z}\setminus N\mathbb{Z}} u_l e^{ilt}, \qquad
        z(t) = \sum_{l\in\mathbb{Z}\setminus N\mathbb{Z}} z_l e^{ilt}.
    \end{equation*}
    By Parseval's identity,
    \begin{align*}
        \|q\|_\omega^2 &= 2\pi \sum_{l \in \mathbb{Z} \setminus N \mathbb{Z}} ((l - \omega)^2 |u_l|^2 + l^2 |z_l|^2),\\
        \|q\|_{H^1}^2 &= 2 \pi \sum_{l \in \mathbb{Z} \setminus N \mathbb{Z}} (1 + l^2) (|u_l|^2 + |z_l|^2).
    \end{align*}
    Since $\omega\notin\mathbb{Z}$, there exist constants $c_\omega,C_\omega>0$    such that
    \begin{equation*}
        c_\omega (1 + l^2) \leq (l-\omega)^2 \leq C_\omega(1 + l^2),\qquad c_\omega (1 + l^2) \leq l^2 \leq C_\omega (1 + l^2)
    \end{equation*}
    for every $l\in\mathbb{Z}\setminus N\mathbb{Z}$.
    Consequently,
    \begin{equation*}
        c_\omega\|q\|_{H^1}^2
        \leq\|q\|_\omega^2
        \leq C_\omega\|q\|_{H^1}^2
        \qquad(q\in\mathcal{H}).
    \end{equation*}
    This completes the proof.
\end{proof}

\begin{lem}\label{lem:circ-sol-sf}
    Let $l\in\{1,\ldots,N-1\}$ be coprime to $N$, and suppose that $\omega$ satisfies \eqref{eq:local-min} for this $l$.

    Then there exists $\varepsilon_0>0$ such that, for every $\varepsilon\in[0,\varepsilon_0]$, the functional $\mathcal{A}_\omega^\varepsilon$
    admits a circular local minimizer $L_l^\varepsilon$ with winding number $l$ modulo rotations.

    Its radius $R_{l,\omega}^\varepsilon$ is the unique positive solution of
    \begin{equation*}
        12(\omega-l)^2R^4
        -6S_NR-\varepsilon(N^2-1)=0.
    \end{equation*}
    Moreover,
    \begin{equation*}
        R_{l,\omega}^\varepsilon
        \downarrow R_{l,\omega} :=R_{l,\omega}^0
        \qquad\text{as }\varepsilon\downarrow0.
    \end{equation*}
\end{lem}

\begin{proof}
    Consider the planar circular orbit
    \begin{equation*}
        q_R^{(l)}=R(\cos lt,\sin lt,0)
    \end{equation*}
    with winding number $l$ and radius $R$.
    Then
    \begin{align*}
        \mathcal{A}_\omega^\varepsilon(q_R^{(l)}) &= \mathcal{K}_\omega(q_R^{(l)}) + \mathcal{U}^\varepsilon(q_R^{(l)})\\
        &= \pi \left( (\omega-l)^2R^2 + \frac{S_N}{R} + \frac{\varepsilon(N^2-1)}{12R^2} \right).
    \end{align*}
    Differentiating with respect to $R$, we obtain
    \begin{equation*}
        2(\omega-l)^2R - \frac{S_N}{R^2} - \frac{\varepsilon(N^2-1)}{6R^3} = 0,
    \end{equation*}
    or equivalently,
    \begin{equation*}
        12(\omega-l)^2 R^4 - 6S_NR - \varepsilon(N^2-1) = 0.
    \end{equation*}
    Since the action is strictly convex as a function
    of $R>0$ and tends to infinity as
    $R \to 0$ and $R \to \infty$, there is a unique positive critical radius $R_{l,\omega}^\varepsilon$.
    
    The implicit function theorem shows that $R_{l,\omega}^\varepsilon$ depends smoothly on $\varepsilon$ near zero.
    Moreover, the radius is increasing in
    $\varepsilon$, and therefore
    \begin{equation*}
        R_{l,\omega}^\varepsilon \downarrow R_{l,\omega} \qquad\text{as }\qquad\varepsilon\downarrow0.
    \end{equation*}

    By Lemma \ref{lem:local-min} and its proof, the Hessian of $\mathcal{A}_\omega$ at $L_l$ is positive on a complement to the tangent direction of the $SO(2)$-orbit.
    Since the circular solutions and the Hessians of $\mathcal{A}_\omega^\varepsilon$ depend continuously on $\varepsilon$, this positivity persists for all sufficiently small $\varepsilon \geq 0$.
    Hence $L_l^\varepsilon$ is a strict local minimizer of $\mathcal{A}_\omega^\varepsilon$ modulo rotations.
\end{proof}

\begin{lem}\label{lem:ps-cond}
    For any $\varepsilon>0$ and $c>0$, the action functional $\mathcal{A}_\omega^\varepsilon$ satisfies the Palais-Smale condition at level $c$ on $\hat{\mathcal{H}}$
\end{lem}

\begin{proof}
    Let $(q_m)_{m=1}^\infty \subset \hat{\mathcal{H}}$ be a Palais-Smale sequence at level $c$.
    Thus
    \begin{equation*}
        \mathcal{A}_\omega^\varepsilon(q_m)\to c,
        \qquad
        \|D\mathcal{A}_\omega^\varepsilon(q_m)\|_{\mathcal{H}^*}
        \to0.
    \end{equation*}
    Since $\mathcal{A}_\omega^\varepsilon(q_m) \to c\ (m \to \infty)$, the sequence $\mathcal{A}_\omega^\varepsilon(q_m)$ is bounded.
    By Lemma \ref{lem:norm-equivalence}, we obtain the boundedness of $\|q_m\|_{H^1}$.
    Passing to a subsequence, we may assume that $q_m \rightharpoonup q_*$ weakly in $\mathcal{H}$.    
    By the compact Sobolev embedding $H^1 \hookrightarrow C^0$, $q_m$ also converges uniformly to $q_*$. 
    Thanks to the strong force modification, we have $q_* \in \hat{\mathcal{H}}$.
    In fact, if $(q_m)$ converges weakly to $q_* \in \partial \hat{\mathcal{H}}$ as $m \to \infty$, then $\mathcal{A}_\omega^\varepsilon(q_m) \to \infty$ as $m \to \infty$.

    Now, we prove that $q_m$ converges strongly to $q_*$.
    Since $\|D \mathcal{A}_\omega^\varepsilon(q_m)\|_{\mathcal{H}^*} \to 0$ and $\|q_m\|_{H^1}$ is bounded, 
    \begin{align*}
        D \mathcal{A}_\omega^\varepsilon(q_m)[q_* - q_m] = D \mathcal{K}_\omega(q_m)[q_*- q_m] + D\mathcal{U}^\varepsilon(q_m)[q_*-q_m] \to 0.
    \end{align*}
    Since $q_m$ converges uniformly to the collision-free loop $q_* \in \hat{\mathcal{H}}$, the mutual distances are uniformly bounded away from zero for all sufficiently large $m$.
    Hence $D \mathcal{U}^\varepsilon(q_m)[q_* - q_m] \to 0$.
    Now, 
    \begin{equation*}
        D \mathcal{K}_\omega(q_m) [q_* - q_m] = \int_0^{2\pi} \langle \dot q_* - \omega \mathbb{J} q_* , (\dot q_ * - \dot q_m) - \omega \mathbb{J} (q_* - q_m) \rangle\, dt -\|q_* - q_m\|_\omega^2 \to 0.
    \end{equation*}
    Since the first term of the right-hand side tends to $0$, we obtain $\|q_* - q_m\|_\omega \to 0$.
    By Lemma \ref{lem:norm-equivalence}, this completes the proof.
\end{proof}

\begin{lem}\label{lem:fredholm}
    Let $\varepsilon >0$ and $q_* \in \hat{\mathcal{H}}$ be a critical point of the action functional $\mathcal{A}_\omega^\varepsilon$.
    Then, $D^2\mathcal{A}_\omega^\varepsilon(q_*)$ is a Fredholm operator.
\end{lem}

\begin{proof}
    Since $\hat{\mathcal{H}}$ is open in  $\mathcal{H}$, we have
    $T_{q_*}\hat{\mathcal{H}}=\mathcal{H}$.

    By Lemma \ref{lem:norm-equivalence},
    there exists $c_\omega>0$ such that
    \begin{equation*}
        D^2\mathcal{K}_\omega(q_*)[\eta,\eta]
        =\|\eta\|_\omega^2
        \geq c_\omega\|\eta\|_{H^1}^2
    \end{equation*}
    for every $\eta\in\mathcal{H}$.
    Hence the operator associated with $D^2\mathcal{K}_\omega$ is  invertible by the Lax-Milgram theorem.

    We next show that the operator associated with $D^2\mathcal{U}^\varepsilon(q_*)$ is compact.
    Set
    \begin{equation*}
        W^\varepsilon(x) :=\frac{1}{|x|} + \frac{\varepsilon}{|x|^2}, \qquad x\neq0,
    \end{equation*}
    and
    \begin{equation*}
        \Delta_j\eta(t) :=\eta(t)-\eta(t+j\tau).
    \end{equation*}
    For $\eta_1,\eta_2\in\mathcal{H}$,
    \begin{align*}
        &D^2\mathcal{U}^\varepsilon(q_*) [\eta_1,\eta_2]=  \frac12\sum_{j=1}^{N-1} \int_0^{2\pi} \left\langle D^2W^\varepsilon (\Delta_jq_*(t)) \Delta_j\eta_1(t), \Delta_j\eta_2(t) \right\rangle\,dt.
    \end{align*}
    Since $q_*\in\hat{\mathcal{H}}$, $D^2W_\varepsilon(\Delta_jq_*(t))$ are uniformly bounded in $t$.
    Moreover, the maps $\Delta_j:\mathcal{H} \rightarrow L^2(\mathbb{R}/2\pi\mathbb{Z}, \mathbb{R}^3)$ are compact by the compact embedding $H^1\hookrightarrow L^2$.
    Therefore the operator associated
    with $D^2\mathcal{U}^\varepsilon(q_*)$
    is compact.

    Consequently, the Hessian operator associated with $D^2\mathcal{A}_\omega^\varepsilon(q_*)$ is a compact perturbation of an invertible operator, and is thus Fredholm.
\end{proof}

\subsection{Generalized solution}

We first recall the notion of a generalized solution, introduced by Bahri and Rabinowitz \cite{BahriRabinowitz89, BahriRabinowitz91}.
Roughly speaking, a generalized solution is a classical solution away from collisions, while collisions may occur on a set of times of measure zero.
We refer to \cite{AmbrosettiCotiZelati93} for further discussion of generalized solutions.
We adopt the stronger definition used in \cite{FerrarioTerracini04, Yu19}.

\begin{dfn}
    Let $I\subset\mathbb{R}$ be either a bounded interval in $\mathbb{R}$ or $\mathbb{R}/2\pi\mathbb{Z}$ and $Q=(q_1,\ldots,q_N) \in H^1(I,\mathcal{Q})$.
    We define the total energy by
    \begin{equation*}
        E(Q(t),\dot Q(t)) := \frac12\sum_{j=1}^N |\dot q_j(t)-\omega\mathbb{J}q_j(t)|^2 - \sum_{1\leq j<k\leq N} \frac{1}{|q_j(t)-q_k(t)|}.
    \end{equation*}
    For any subset $\mathcal{I}\subset\{1,\ldots,N\}$, we define the energy of the $\mathcal{I}$-cluster by
    \begin{align*}
        E_{\mathcal{I}}(Q(t),\dot Q(t)):= \frac12\sum_{j\in\mathcal{I}} |\dot q_j(t)-\omega\mathbb{J}q_j(t)|^2 -\sum_{\substack{j<k\\j,k\in\mathcal{I}}}
        \frac{1}{|q_j(t)-q_k(t)|}.
    \end{align*}
\end{dfn}

\begin{dfn}
    A path $Q=(q_1,\ldots,q_N) \in H^1(I,\mathcal{Q})$ is called a generalized solution if it satisfies the following conditions:
    \begin{itemize}
        \item The set of collision times $Q^{-1}(\Delta) := \{t\in I\mid Q(t)\in\Delta\}$ has measure zero.
        \item $Q$ is of class $C^2$ and
        satisfies \eqref{eq:rotating}
        on $I\setminus Q^{-1}(\Delta)$.
        \item The total energy $E(Q(t),\dot Q(t))$ is constant on $I\setminus Q^{-1}(\Delta)$.
        \item For any subset $\mathcal{I}\subset\{1,\ldots,N\}$
        and any subinterval $J\subset I$,  if
        \begin{equation*}
            q_j(t)\neq q_k(t) \qquad \text{for all } j\in\mathcal{I},\ k\notin\mathcal{I},\ t\in J,
        \end{equation*}
        then the cluster energy $E_{\mathcal{I}}(Q(t),\dot Q(t)) \in H^1(J,\mathbb{R})$.
        In particular, the cluster energy  is continuous on $J$.
    \end{itemize}
\end{dfn}

We next introduce the notion of weak critical points.
This approach was already used in earlier works \cite{Tanaka93, Tanaka94}.
We follow the definition given in \cite{ArioliBarutelloTerracini06, Yu19}.

\begin{dfn}
    Let $q_*\in\mathcal{H}$ satisfy $\mathcal{A}_\omega(q_*)<\infty$.
    The loop $q_*$ is called a weak critical point of $\mathcal{A}_\omega$ if there exist a sequence of positive numbers $\varepsilon_m\to0$ and a sequence of loops $q^{\varepsilon_m} \in \hat{\mathcal{H}}$ satisfying the following conditions:
    \begin{itemize}
        \item There exists a constant $C>0$ such that $ \mathcal{A}_\omega^{\varepsilon_m} (q^{\varepsilon_m}) \leq C$ for all $m$.
        \item For every $m$, the loop $q^{\varepsilon_m}$ is a critical point of $\mathcal{A}_\omega^{\varepsilon_m}$.
        \item The sequence $q^{\varepsilon_m}$  converges weakly to $q_*$ in $\mathcal{H}$.
    \end{itemize}
    We define the weak Morse index of a weak critical point $q_*$ by
    \begin{equation*}
        m^-_w(q_*,\mathcal{A}_\omega) := \inf_{\{q^{\varepsilon_m}\}} \liminf_{m\to\infty} m^-(q^{\varepsilon_m}, \mathcal{A}_\omega^{\varepsilon_m}),
    \end{equation*}
    where the infimum is taken over all sequences satisfying the definition of a weak critical point.
\end{dfn}

\begin{rem}\label{rem:morse_ind}
    Suppose that a weak critical point $q_*$ is collision-free.
    Then $q_*$ is a critical point of $\mathcal{A}_\omega$, and its ordinary Morse index satisfies
    \begin{equation*}
        m^-(q_*,\mathcal{A}_\omega) \leq m^-_w(q_*,\mathcal{A}_\omega).
    \end{equation*}
    Indeed, for any admissible approximating sequence $q^{\varepsilon_m}\to q_*$, the collision-freeness implies
    \begin{equation*}
        D^2\mathcal{A}_\omega^{\varepsilon_m} (q^{\varepsilon_m}) \to D^2\mathcal{A}_\omega(q_*)
    \end{equation*}
    in operator norm.
    Hence every finite-dimensional negative subspace of the limiting Hessian remains negative for sufficiently large $m$.
    Taking the liminf and then the infimum over all admissible approximating sequences yields the desired inequality.
\end{rem}

\begin{lem}
    Let $q_*\in\mathcal{H}$ be a weak critical point of $\mathcal{A}_\omega$.
    Then
    \begin{equation*}
        Q_*(t):= \left( q_*(t),q_*(t+\tau),\ldots, q_*(t+(N-1)\tau) \right)
    \end{equation*}
    is a generalized solution of \eqref{eq:rotating}.
    In particular, $Q_*$ satisfies \eqref{eq:rotating} at every collision-free time.
\end{lem}

\begin{proof}
    The proof follows from \cite[Proposition 2.1]{Yu19}.
    By Palais' principle of symmetric criticality \cite{Palais79}, every critical point of $\mathcal{A}_\omega^\varepsilon$ corresponds to a critical point of the full modified action in the rotating frame.
    Transforming these critical points to the inertial frame, we obtain critical points of the modified action in the inertial frame, since the transformation preserves the action and its first variation.
    Moreover, the transformation preserves weak $H^1$ convergence.
    Therefore, the limit is a weak critical point in the sense of \cite{Yu19}.
    By \cite[Proposition 2.1]{Yu19}, it is a generalized solution
    in the inertial frame.
    Transforming back to the rotating frame completes the proof.
\end{proof}

Let $k\in\{1,\ldots,N-2\}$ be such that both $k$ and $k+1$ are coprime to $N$.
Suppose that $\omega\in(0,N)\setminus\mathbb{Z}$ satisfies \eqref{eq:local-min} for $l=k,k+1$.
Then there exists $\varepsilon_0>0$ such that, for every $\varepsilon\in[0,\varepsilon_0]$, the circular orbits $L_k^\varepsilon$ and $L_{k+1}^\varepsilon$ are strict local minimizers of $\mathcal{A}_\omega^\varepsilon$ modulo rotations.

For $\varepsilon \in [0,\varepsilon_0]$, define
\begin{equation*}
    \Gamma^\varepsilon := \left\{ \gamma\in C([0,1],\hat{\mathcal{H}}) \ \middle|\  \gamma(0)\in L_k^\varepsilon,\ \gamma(1)\in L_{k+1}^\varepsilon \right\}.
\end{equation*}
It is easy to check $\Gamma^\varepsilon \neq \emptyset$.
In Section \ref{sec:minimax-estimate}, we construct a path contained in $\Gamma^0$.
A similar construction can be carried out for $\Gamma^\varepsilon$.

\begin{prop}\label{prop:approximation-critical-pt}
    For every $\varepsilon\in(0,\varepsilon_0]$, there exists a critical point $q^\varepsilon\in\hat{\mathcal{H}}$ of $\mathcal{A}_\omega^\varepsilon$  such that
    \begin{equation*}
        \mathcal{A}_\omega^\varepsilon(q^\varepsilon) =c^\varepsilon := \inf_{\gamma\in\Gamma^\varepsilon} \max_{s\in[0,1]} \mathcal{A}_\omega^\varepsilon(\gamma(s)).
    \end{equation*}
    Moreover,
    \begin{equation*}
        m^-(q^\varepsilon, \mathcal{A}_\omega^\varepsilon)\leq1.
    \end{equation*}
\end{prop}

\begin{proof}
    By Lemma \ref{lem:circ-sol-sf}, since $L_k^\varepsilon$ and $L_{k+1}^\varepsilon$ are distinct strict local minimizers modulo rotations, there exist disjoint neighborhoods of these orbits whose boundaries have action values strictly greater than those of the corresponding orbits.
    Moreover, since each $\mathbb{S}^1$ orbit is path-connected and the action is constant along it, the minimax value is unchanged if we fix one endpoint in each orbit.
    Consequently,
    \begin{equation*}
        c^\varepsilon > \max\left\{ \mathcal{A}_\omega^\varepsilon (L_k^\varepsilon), \mathcal{A}_\omega^\varepsilon (L_{k+1}^\varepsilon) \right\}.
    \end{equation*}
    Moreover, the strong force modification implies
    \begin{equation*}
        \liminf_{\substack{ q \in \hat{\mathcal{H}}\\ \operatorname{dist}(q,\partial \hat{\mathcal{H}})\to0 }}\mathcal{A}^\varepsilon_\omega (q) \to \infty.
    \end{equation*}
    Thus, by Lemmas \ref{lem:ps-cond} and \ref{lem:fredholm}, we can apply Theorem \ref{thm:mountain-pass} to obtain a critical point $q^\varepsilon$ at level $c^\varepsilon$ with Morse index at most one.
\end{proof}

\begin{prop}\label{prop:minimax-convergence}
    The minimax value is nondecreasing in $\varepsilon$, that is, $c^{\varepsilon_1} \leq c^{\varepsilon_2} \ (0\leq\varepsilon_1 \leq \varepsilon_2\leq\varepsilon_0)$.
    Moreover, $\lim_{\varepsilon\downarrow0}c^\varepsilon=c^0$.
    Let $\varepsilon_m>0$ satisfy $\varepsilon_m\to0$ and $q^{\varepsilon_m}$ be a critical point obtained in Proposition \ref{prop:approximation-critical-pt}.
    Then $(q^{\varepsilon_m})$ has a subsequence converging weakly in $\mathcal{H}$ and uniformly to some $q^0 \in \mathcal{H}$.
    Furthermore, $q^0$ is a weak critical point of $\mathcal{A}_\omega$ satisfying
    \begin{equation*}
        \mathcal{A}_\omega(q^0)\leq c^0, \qquad m_w^-(q^0,\mathcal{A}_\omega)\leq1.
    \end{equation*}
\end{prop}

\begin{proof}
    We first establish the monotonicity of the minimax values.
    For $l=k,k+1$, let
    \begin{equation*}
        g_l^\varepsilon(R) := \pi\left( (\omega-l)^2R^2 + \frac{S_N}{R} + \frac{\varepsilon(N^2-1)}{12R^2} \right)
    \end{equation*}
    be the action of a circular loop with winding number $l$ and radius $R$.
    The function $g_l^\varepsilon$ is strictly convex on $(0,\infty)$ and attains its unique minimum at $R_{l,\omega}^\varepsilon$.
    Moreover, for $0\leq\varepsilon_1\leq\varepsilon_2$, $ R_{l,\omega}^{\varepsilon_1} \leq R_{l,\omega}^{\varepsilon_2}$ by Lemma \ref{lem:circ-sol-sf}.
    Thus,
    \begin{align*}
        \max_{ R\in[R_{l,\omega}^{\varepsilon_1}, R_{l,\omega}^{\varepsilon_2}]} g_l^{\varepsilon_1}(R)=   g_l^{\varepsilon_1}(R_{l,\omega}^{\varepsilon_2}) \leq g_l^{\varepsilon_2} (R_{l,\omega}^{\varepsilon_2}).
    \end{align*}

    Let $\gamma\in\Gamma^{\varepsilon_2}$.
    By connecting the endpoints of $\gamma$ to the corresponding orbits $L_k^{\varepsilon_1}$ and $L_{k+1}^{\varepsilon_1}$ along circular loops with varying radii, we obtain a path $\tilde{\gamma}\in\Gamma^{\varepsilon_1}$.
    Since $\mathcal{A}_\omega^{\varepsilon_1} \leq \mathcal{A}_\omega^{\varepsilon_2}$ on $\hat{\mathcal{H}}$, the preceding
    estimate gives
    \begin{equation*}
        \max_{s\in[0,1]}
        \mathcal{A}_\omega^{\varepsilon_1}
        (\tilde{\gamma}(s))
        \leq
        \max_{s\in[0,1]}
        \mathcal{A}_\omega^{\varepsilon_2}
        (\gamma(s)).
    \end{equation*}
    Taking the infimum over $\gamma\in\Gamma^{\varepsilon_2}$ and $\tilde{\gamma} \in \Gamma^{\varepsilon_1}$, we obtain
    \begin{equation*}
        c^{\varepsilon_1} \leq c^{\varepsilon_2}.
    \end{equation*}
    In particular,
    \begin{equation*}
        c^0\leq c^\varepsilon \leq c^{\varepsilon_0} < \infty \qquad   (0 < \varepsilon \leq \varepsilon_0).
    \end{equation*}

    We next prove that $c^\varepsilon\to c^0$ as $\varepsilon \downarrow 0$.
    Let $\delta>0$.
    By the definition of $c^0$, there exists $\gamma^0\in\Gamma^0$ such that
    \begin{equation*}
        \max_{s\in[0,1]} \mathcal{A}_\omega(\gamma^0(s)) \leq c^0 + \delta.
    \end{equation*}
    Since $\gamma^0 \in C([0,1], \hat{\mathcal{H}})$,
    the compact Sobolev embedding implies that there exists $d>0$ such that
    \begin{equation*}
        |\gamma^0(s)(t) - \gamma^0(s)(t+j\tau)| \geq d
    \end{equation*}
    for every $s\in[0,1]$, $t\in\mathbb{R}/2\pi\mathbb{Z}$, and $j=1,\ldots,N-1$.
    Consequently, there exists a constant $C_{\gamma^0}>0$, independent of $\varepsilon$, such that
    \begin{equation*}
        \max_{s\in[0,1]} \mathcal{A}_\omega^\varepsilon (\gamma^0(s)) \leq \max_{s\in[0,1]} \mathcal{A}_\omega(\gamma^0(s)) + C_{\gamma^0}\varepsilon \leq c^0 + \delta + C_{\gamma^0}\varepsilon.
    \end{equation*}
    We modify the endpoints of $\gamma^0$ by connecting $L_l^0$ to $L_l^\varepsilon$ along circular loops with radii between $R_{l,\omega}^0$ and $R_{l,\omega}^\varepsilon$, for $l=k,k+1$.
    Since $g_l^\varepsilon$ is strictly convex and minimized at $R_{l,\omega}^\varepsilon$,
    \begin{align*}
        \max_{R \in[R_{l,\omega}^0, R_{l,\omega}^\varepsilon]} g_l^\varepsilon(R) = g_l^\varepsilon(R_{l,\omega}^0).
    \end{align*}
    Concatenating these radial paths with $\gamma^0$ yields a path in $\Gamma^\varepsilon$.
    Therefore,
    \begin{align*}
        c^\varepsilon \leq \max \left\{c^0+\delta + C_{\gamma^0}\varepsilon,\ g_k^\varepsilon (R_{k,\omega}^0),\ g_{k+1}^\varepsilon (R_{k+1,\omega}^0)
        \right\}.
    \end{align*}
    Since for $l=k, k+1$, $ g_l^\varepsilon(R_{l,\omega}^0)\to g_l^0 (R_{l,\omega}^0)$ as $\varepsilon \downarrow0$, taking the limit supremum gives
    \begin{equation*}
        \limsup_{\varepsilon \downarrow 0} c^\varepsilon\leq c^0+\delta.
    \end{equation*}
    Since $\delta>0$ is arbitrary,
    \begin{equation*}
        \limsup_{\varepsilon\downarrow0} c^\varepsilon\leq c^0.
    \end{equation*}
    Combining this with $c^0\leq c^\varepsilon$, we conclude that
    \begin{equation*}
        \lim_{\varepsilon\downarrow0} c^\varepsilon=c^0.
    \end{equation*}

    Finally, let $\varepsilon_m\to0$ and $q^{\varepsilon_m}$ the critical points obtained in
    Proposition \ref{prop:approximation-critical-pt}.
    By the preceding estimates,
    \begin{equation*}
        \mathcal{A}_\omega^{\varepsilon_m}(q^{\varepsilon_m}) = c^{\varepsilon_m} \to c^0.
    \end{equation*}
    Since $\mathcal{U}^{\varepsilon_m} \geq 0$,
    \begin{equation*}
        \frac12 \|q^{\varepsilon_m}\|_\omega^2 \leq c^{\varepsilon_m} \leq c^{\varepsilon_0}
    \end{equation*}
    for all sufficiently large $m$.
    By Lemma \ref{lem:norm-equivalence}, $(q^{\varepsilon_m})$ is bounded in $\mathcal{H}$.
    Passing to a subsequence, we may assume that
    \begin{equation*}
        q^{\varepsilon_m} \rightharpoonup q^0 \qquad\text{weakly in }\mathcal{H}.
    \end{equation*}
    By the compact Sobolev embedding $H^1\hookrightarrow C^0$, the convergence is also uniform.
    By the weak lower semicontinuity of $\mathcal{K}_\omega$ and Fatou's lemma applied to
    the Newtonian potential,
    \begin{align*}
        \mathcal{A}_\omega(q^0) \leq \liminf_{m\to\infty} \mathcal{A}_\omega (q^{\varepsilon_m}) \leq \liminf_{m\to\infty} \mathcal{A}_\omega^{\varepsilon_m} (q^{\varepsilon_m}) = c^0<\infty.
    \end{align*}
    Since each $q^{\varepsilon_m}$ is a critical point of $\mathcal{A}_\omega^{\varepsilon_m}$,
    the preceding estimates and convergence properties show that $q^0$ is a weak critical point of $\mathcal{A}_\omega$.
    Moreover, by Proposition \ref{prop:approximation-critical-pt}, $m^-(q^{\varepsilon_m}, \mathcal{A}_\omega^{\varepsilon_m}) \leq 1$ for every $m$.
    Hence, by the definition of the weak Morse index of a weak critical point,
    \begin{equation*}
        m_w^-(q^0,\mathcal{A}_\omega)\leq1.
    \end{equation*}
    This completes the proof.
\end{proof}

We first show that circular solutions other than the two endpoint orbits have Morse index at least two.

\begin{lem}\label{lem:other-circular-index}
    Suppose that $\omega\in(k,k+1)$.
    Let $l \in \mathbb{Z} \setminus \{k,k+1\}$ be coprime to $N$.
    Then the circular solution $q^{(l)}$ with winding number $l$ satisfies
    \begin{equation*}
        m^-(q^{(l)},\mathcal{A}_\omega) \geq 2.
    \end{equation*}
\end{lem}

\begin{proof}
    We consider vertical variations
    \begin{equation*}
        \eta(t) = (0, 0, a\cos t + b\sin t), \qquad a,b \in \mathbb{R}.
    \end{equation*}
    By the computation in Appendix \ref{sec:lem-proof}, we have
    \begin{align*}
        D^2\mathcal{A}_\omega(q^{(l)}) [\eta,\eta] &= \pi (a^2 + b^2) \left( 1 - \frac{(\omega-l)^2}{S_N} \sum_{j=1}^{N-1} \frac{\rho_{1,j}^2}{\rho_{l,j}^3} \right)\\
        &= \pi (a^2 + b^2) \left( 1 - (\omega - l)^2 \phi_1 \right),
    \end{align*}
    where 
    \begin{align*}
        \rho_{r,j} &:= |1 - e^{irj\tau}| = 2 \left| \sin \frac{r j \tau}{2}\right| = 2 \left| \sin\frac{r j \pi}{N} \right|,\qquad r \in \mathbb{Z}\\
        \phi_r &:= \frac{1}{S_N} \sum_{j = 1}^{N-1} \frac{\rho_{r,j}^2}{\rho_{l,j}^3},\qquad r \in \mathbb{Z}.
    \end{align*}
    Since $l$ is coprime to $N$, H\"older's inequality gives $\phi_1\geq1$ (see Appendix \ref{sec:lem-proof} for details). 
    Moreover, since $\omega\in(k,k+1)$ and $l \notin \{k,k+1\}$, we have
    \begin{equation*}
        |\omega-l| > 1.
    \end{equation*}
    Consequently,
    \begin{equation*}
        1-(\omega-l)^2 \phi_1 < 0.
    \end{equation*}
    Thus the second variation is negative definite on the two-dimensional subspace
    \begin{equation*}
        \operatorname{span}_{\mathbb{R}} \left\{ (0,0,\cos t), (0,0,\sin t) \right\}.
    \end{equation*}
    Therefore, $m^-(q^{(l)},\mathcal{A}_\omega)\geq2$.
\end{proof}

\subsection{Estimates of the number of two-body collisions}

To estimate the number of binary collisions of the generalized solution corresponding to a weak critical point obtained in Proposition \ref{prop:minimax-convergence}, we use the results of \cite{Tanaka93} and their generalization in \cite{Yu19}.

We now consider the action functional in the inertial frame.
Let $q^0$ be the weak critical point obtained in Proposition \ref{prop:minimax-convergence}, and set
\begin{equation*}
    X^0(t) := R_z(-\omega t) \left( q^0(t), q^0(t+\tau), \ldots, q^0(t+(N-1)\tau) \right),
\end{equation*}
where the rotation acts on each component of the configuration.

Since $X^0$ is a generalized solution, its collision set has measure zero.
By the choreography symmetry, we may choose $a \in \mathbb{R}$ such that $X^0(a+j\tau)$ is collision-free for every $j\in\mathbb{Z}$.
We restrict $X^0$ to $[a,a+\tau]$.
Then
\begin{equation*}
    X^0\in H^1([a,a+\tau],\mathcal{X}),
\end{equation*}
where
\begin{equation*}
    \mathcal{X} := \left\{ X = (x_1,\ldots,x_N)\in\mathbb{R}^{3N} \ \middle|\ \sum_{j=1}^N x_j=0 \right\}.
\end{equation*}

We consider the action functional
\begin{equation*}
    \mathcal{A}(X;a,a+\tau) := \int_a^{a+\tau} L(X,\dot X)\,dt,
\end{equation*}
where
\begin{equation*}
    L(X,\dot X) := \frac12\sum_{j=1}^N|\dot x_j|^2 + \sum_{1\leq j<k\leq N} \frac{1}{|x_j-x_k|},
\end{equation*}
on the space
\begin{equation*}
    H^1(X^0) := \left\{ X \in H^1([a,a+\tau],\mathcal{X}) \ \middle| X(a)=X^0(a),\ X(a+\tau)=X^0(a+\tau) \right\}.
\end{equation*}

We also define the modified action
\begin{align*}
    \mathcal{A}^\varepsilon(X;a,a+\tau) := \int_a^{a+\tau} \left( \frac12\sum_{j=1}^N|\dot x_j|^2 + \sum_{1\leq j<k\leq N} \left( \frac{1}{|x_j-x_k|} + \frac{\varepsilon}{|x_j-x_k|^2} \right) \right)\,dt.
\end{align*}

We denote by $m_{w,[a,a+\tau]}^-(X,\mathcal{A})$ the weak Morse index of a weak critical point with fixed endpoints.
For a collision-free critical point $X^\varepsilon$, the corresponding index $m_{a,a+\tau}^-(X^\varepsilon, \mathcal{A}^\varepsilon)$ is defined using variations in $H_0^1([a,a+\tau],\mathcal{X})$.

\begin{lem}\label{lem:index-comparison}
    Let $q^0$ be a weak critical point of $\mathcal{A}_\omega$ and let $X^0$ be its corresponding configuration in the inertial frame.
    Then
    \begin{equation*}
        m_{w,[a,a+\tau]}^-(X^0,\mathcal{A}) \leq m_w^-(q^0,\mathcal{A}_\omega).
    \end{equation*}
\end{lem}

\begin{proof}
    Every fixed-endpoint variation $v=(v_1,\ldots,v_N) \in H_0^1([a,a+\tau],\mathcal{X})$ induces a variation $\eta\in\mathcal{H}$ defined by
    \begin{equation*}
        \eta(t+(j-1)\tau) = R_z(\omega t)v_j(t), \qquad t \in [a, a + \tau],\qquad j = 1,\cdots ,N.
    \end{equation*}
    Since $v$ vanishes at both endpoints, the resulting loop satisfies the periodic boundary condition.
    Moreover, the center-of-mass constraint implies that $\eta\in\mathcal{H}$.
    This correspondence is linear and injective, and preserves the second variation.
    Consequently, $m_{[a,a+\tau]}^- (X^\varepsilon,\mathcal{A}^\varepsilon) \leq m^-(q^\varepsilon, \mathcal{A}_\omega^\varepsilon)$.
    Taking the liminf as $m \to \infty$ and taking the inf over all approximation sequences completes the proof.
\end{proof}

We now recall the following result of \cite{Yu19}, specialized to the Newtonian potential.

\begin{thm}[{\cite[Theorem 1.2]{Yu19}}]\label{thm:col-index}
    Let $d\geq3$ and $X \in H^1([T_1,T_2], \mathcal{X})$ a weak critical point of the action.
    Let $\mathcal{B}(X)$ denote the number of binary collisions occurring in $(T_1,T_2)$, where simultaneous binary collisions are counted separately.
    Then
    \begin{equation*}
        (d - 2) \mathcal{B}(X) \leq m_{w,[T_1,T_2]}^-(X,\mathcal{A}).
    \end{equation*}
\end{thm}

\subsection{Proof of Theorem \ref{thm:main-generalilzed}}

We are now ready to prove Theorem \ref{thm:main-generalilzed}.

By Proposition \ref{prop:minimax-convergence}, there exists a weak critical point $q^0$ such that $m_w^-(q^0,\mathcal{A}_\omega) \leq 1$.
We show that the corresponding generalized solution is not a circular solution.
Suppose, for contradiction, that $q^0\in L_l^0$ for some integer $l$ coprime to $N$.
If $l \notin \{k, k+1\}$, Lemma \ref{lem:other-circular-index} implies that the Morse index of $q^0$ is at least $2$.
Since $q^0$ is collision-free, its weak Morse index is not smaller than its ordinary Morse index by Remark \ref{rem:morse_ind}.
This contradicts $m_w^-(q^0,\mathcal{A}_\omega) \leq 1$.
If $l\in\{k,k+1\}$, the collision-freeness of $q^0$, together with the criticality of $q^{\varepsilon_m}$, implies that $q^{\varepsilon_m}$ converges strongly to $q^0$ in $\mathcal{H}$.
Consequently,
\begin{equation*}
    \mathcal{A}_\omega(q^0) = \lim_{m\to\infty} \mathcal{A}_\omega^{\varepsilon_m} (q^{\varepsilon_m}) = c^0.
\end{equation*}
This contradicts the inequality
\begin{equation*}
    c^0 > \max\left\{ \mathcal{A}_\omega(L_k^0), \mathcal{A}_\omega(L_{k+1}^0) \right\}.
\end{equation*}
Therefore, $q^0$ does not correspond to a circular solution.

Let $X^0$ be the corresponding configuration in the inertial frame,
restricted to $[a,a+\tau]$.
By Lemma \ref{lem:index-comparison},
\begin{equation*}
    m_{w,[a,a+\tau]}^-(X^0,\mathcal{A}) \leq m_w^-(q^0,\mathcal{A}_\omega) \leq 1.
\end{equation*}
Since $d=3$, Theorem \ref{thm:col-index} gives
\begin{equation*}
    \mathcal{B}(X^0) \leq m_{w,[a,a+\tau]}^-(X^0,\mathcal{A}) \leq 1.
\end{equation*}
Thus there exists a non-circular generalized relative choreography with relative period $2\pi$. 
Moreover, it has at most one binary collision in a fundamental time interval of length $\tau=2\pi/N$.

\begin{rem}
    This theorem extends the result of \cite{ArioliBarutelloTerracini06} to general odd $N$ and suitable angular velocities $\omega$.
    However, the argument does not provide an upper bound on the number of collisions involving three or more bodies.
\end{rem}

\section{Estimates for the Minimax Value}\label{sec:minimax-estimate}

In this section, we construct a test path connecting the two circular orbits $L_k^0$ and $L_{k+1}^0$.
The maximum of the action along this path provides an upper bound for the minimax value $c^0$.

\subsection{An upper bound for the minimax value}

We parametrize the test path by $\theta\in[0,\pi/2]$.
Fix $h\in\mathbb{R}\setminus\{0\}$.
For $j=1,\ldots,N-1$, set
\begin{equation*}
    a_j:=\sin\frac{kj\tau}{2},\qquad b_j:=\sin\frac{(k+1)j\tau}{2},\qquad s_j:=\sin\frac{j\tau}{2},
\end{equation*}
and define
\begin{equation*}
    d_{j,h}(\theta,t) := \left(a_j^2\cos^2\theta + b_j^2\sin^2\theta + a_jb_j\sin2\theta
    \cos\left(t+\frac{j\tau}{2}\right) + h^2s_j^2\sin^22\theta
    \cos^2\left(t+\frac{j\tau}{2}\right)\right)^{1/2}.
\end{equation*}

Let
\begin{align*}
    K_h(\theta) &:=\pi \left((\omega-k)^2 \cos^2\theta + (\omega-k-1)^2\sin^2\theta + \frac{h^2}{2}\sin^22\theta \right),\\
    P_h(\theta) &:= \sum_{j=1}^{(N-1)/2} \int_0^{2\pi} \frac{dt}{d_{j,h}(\theta,t)},\\
    R_h(\theta) &:= \left( \frac{P_h(\theta)}{4K_h(\theta)} \right)^{1/3}.
\end{align*}

\begin{lem}\label{lem:minimax_upper}
    For every $h\in\mathbb{R}\setminus\{0\}$, the minimax value $c^0$ satisfies
    \begin{equation*}
        c^0 \leq \max_{\theta\in[0,\pi/2]} \frac{3}{2^{4/3}} P_h(\theta)^{2/3} K_h(\theta)^{1/3}.
    \end{equation*}
\end{lem}

\begin{proof}
    Identifying the $xy$-plane with $\mathbb{C}$, we define
    \begin{equation*}
        q_{\theta,h}(t) := R_h(\theta) \left( \cos\theta\,e^{ikt} + \sin\theta\,e^{i(k+1)t},\  h\sin2\theta\sin t \right).
    \end{equation*}
    Since $k$, $k+1$, and $1$ are coprime to $N$, we have
    \begin{equation*}
        \sum_{r=0}^{N-1} q_{\theta,h}(t+r\tau)=0.
    \end{equation*}
    Thus $q_{\theta,h}\in\mathcal{H}$.
    We next verify that the path is collision-free.
    A direct computation gives
    \begin{equation*}
        |q_{\theta,h}(t) - q_{\theta,h}(t+j\tau)| = 2 R_h(\theta) d_{j,h}(\theta,t)
    \end{equation*}
    for $j=1,\cdots,N-1$.

    We claim that $q_{\theta,h}$ is collision-free for every $\theta\in[0,\pi/2]$.
    Indeed, for $0<\theta<\pi/2$, if $d_{j,h}(\theta,t)=0$, then $h \neq 0$ implies
    \begin{equation*}
        \cos\left(t+\frac{j\tau}{2}\right)=0.
    \end{equation*}
    Hence
    \begin{equation*}
        d_{j,h}(\theta,t)^2  = \cos^2\theta\sin^2\frac{kj\tau}{2} + \sin^2\theta\sin^2\frac{(k+1)j\tau}{2} > 0,
    \end{equation*}
    a contradiction, since $k$ and $k+1$ are coprime to $N$.
    The endpoints $\theta=0,\pi/2$ are collision-free for the same reason.
    Thus $q_{\theta,h}\in\hat{\mathcal{H}}$  for all $\theta\in[0,\pi/2]$.

    We now verify the endpoint conditions.
    Since $k$ and $k+1$ are coprime to $N$, we have
    \begin{equation*}
        P_h(0)=P_h(\pi/2)=2\pi S_N,
    \end{equation*}
    where
    \begin{equation*}
        S_N = \sum_{j=1}^{N-1}\frac{1}{|1-e^{ij\tau}|} = \sum_{j=1}^{N-1}\frac{1}{2\sin(j\pi/N)}.
    \end{equation*}
    Therefore,
    \begin{align*}
        R_h(0)^3 &= \frac{S_N}{2(\omega-k)^2},\\
        R_h(\pi/2)^3 &=\frac{S_N}{2(\omega-k-1)^2}.
    \end{align*}
    Thus, $R_h(0)$ and $R_h(\pi/2)$ are precisely the radii of the corresponding circular solutions.
    Consequently,
    \begin{equation*}
        q_{0,h}\in L_k^0, \qquad q_{\pi/2,h}\in L_{k+1}^0.
    \end{equation*}
    Thus, after a linear reparametrization, the constructed path belongs to $\Gamma^0$.

    We compute its action.
    The kinetic part satisfies
    \begin{equation*}
        \mathcal{K}_\omega(q_{\theta,h}) = \frac12\int_0^{2\pi} |\dot q_{\theta,h} -\omega\mathbb{J}q_{\theta,h}|^2 \,dt= R_h(\theta)^ 2K_h(\theta).
    \end{equation*}

    Since $N$ is odd, pairing the terms indexed by $j$ and $N-j$ gives
    \begin{align*}
        \mathcal{U}(q_{\theta,h}) &= \frac12\sum_{j=1}^{N-1} \int_0^{2\pi} \frac{dt}{|q_{\theta,h}(t) - q_{\theta,h}(t+j\tau)|}\\
        &=\frac{1}{2R_h(\theta)} \sum_{j=1}^{(N-1)/2} \int_0^{2\pi} \frac{dt}{d_{j,h}(\theta,t)} = \frac{P_h(\theta)}{2R_h(\theta)}.
    \end{align*}
    Hence
    \begin{equation*}
        \mathcal{A}_\omega(q_{\theta,h})= R_h(\theta)^2K_h(\theta) +\frac{P_h(\theta)}{2R_h(\theta)}.
    \end{equation*}
    By the definition of $R_h(\theta)$,
    \begin{align*}
        \mathcal{A}_\omega(q_{\theta,h}) &= \frac{ P_h(\theta)^{2/3} K_h(\theta)^{1/3} }{2^{4/3}} + \frac{ P_h(\theta)^{2/3}K_h(\theta)^{1/3}}{2^{1/3}}\\
        & = \frac{3}{2^{4/3}} P_h(\theta)^{2/3} K_h(\theta)^{1/3}.
    \end{align*}
    Since this is an admissible path, the definition of the minimax value yields
    \begin{align*}
        c^0 &\leq \max_{\theta\in[0,\pi/2]} \mathcal{A}_\omega(q_{\theta,h}) = \max_{\theta\in[0,\pi/2]} \frac{3}{2^{4/3}} P_h(\theta)^{2/3} K_h(\theta)^{1/3}.
    \end{align*}
    This completes the proof.
\end{proof}

\subsection{The case $N=3$}

We now consider the case $N=3$.
The following proposition gives an explicit upper bound for the minimax value.

\begin{prop}\label{prop:minimax-upper-N3}
    Suppose that $N=3$ and $\omega\in(1,2)$.
    Then
    \begin{equation*}
        c^0 \leq \pi \left[ \frac32\left( \sigma^2 +  \sqrt{\sigma^4+18\sigma^2+9} \right) \right]^{1/3},
    \end{equation*}
    where $\sigma=2\omega-3$.
\end{prop}

\begin{proof}
    Since $N=3$, we have $k=1$,
    $\tau=2\pi/3$, and
    $(N-1)/2=1$.
    We choose $h=1/2$ in the test path
    constructed in Lemma
    \ref{lem:minimax_upper}.

    For $j=1,2$, a direct computation gives
    \begin{equation*}
        d_{j,1/2}(\theta,t) = \frac{\sqrt3}{2} \left( 1 + \frac{(-1)^{j+1}}{2} \sin2\theta \cos\left(t+\frac{j\pi}{3}\right) \right).
    \end{equation*}
    In particular, setting $\delta=\omega-1$, we obtain
    \begin{align*}
        K_{1/2}(\theta) &= \pi \left( \delta^2 \cos^2\theta + (1-\delta)^2\sin^2\theta + \frac18\sin^22\theta \right),\\
        P_{1/2}(\theta) &= \frac{4\pi}{ \sqrt3 \sqrt{1-\frac14\sin^22\theta} }.
    \end{align*}
    By the computation in Lemma
    \ref{lem:minimax_upper},
    \begin{align*}
        \mathcal{A}_\omega(q_{\theta,1/2}) &= \frac{3}{2^{4/3}} P_{1/2}(\theta)^{2/3} K_{1/2}(\theta)^{1/3}\\
        &= \pi\left[ 9\frac{ \delta^2\cos^2\theta + (1-\delta)^2\sin^2\theta + \frac18\sin^22\theta}{1-\frac14\sin^22\theta}\right]^{1/3}.
    \end{align*}

    Set
    \begin{equation*}
        \sigma=2\delta-1=2\omega-3, \qquad u=\cos2\theta.
    \end{equation*}
    Then
    \begin{equation*}
        \mathcal{A}_\omega(q_{\theta,1/2}) = \pi\left[ \frac92 \frac{3 + 2\sigma^2 + 4\sigma u-u^2}{3+u^2}\right]^{1/3}.
    \end{equation*}

    A direct calculation shows that the maximum of
    \begin{equation*}
        \frac{3 + 2\sigma^2 + 4\sigma u - u^2}{3 + u^2},\qquad -1\leq u\leq1,
    \end{equation*}
    is attained at
    \begin{equation*}
        u_* = \frac{6\sigma}{3 + \sigma^2 + \sqrt{\sigma^4 + 18 \sigma^2 + 9}},
    \end{equation*}
    and its maximum value is
    \begin{equation*}
        \frac13\left(\sigma^2 + \sqrt{\sigma^4+18\sigma^2+9} \right).
    \end{equation*}
    Therefore,
    \begin{align*}
        \max_{\theta\in[0,\pi/2]} \mathcal{A}_\omega(q_{\theta,1/2}) = \pi\left[ \frac32\left( \sigma^2 + \sqrt{\sigma^4+18\sigma^2+9}\right)\right]^{1/3}.
    \end{align*}
\end{proof}

\begin{rem}
    The choice $h=1/2$ allows us to evaluate the potential term explicitly and obtain an analytic upper bound.
    For general values of $h$, the corresponding integral involves elliptic integrals, making explicit estimates less straightforward.
    Other choices of $h$ may yield sharper upper bounds.
\end{rem}

\subsection{The case $N=5$}

We now consider the case $N=5$.
Although Lemma \ref{lem:minimax_upper} provides an upper bound for the minimax value, the maximum of the action along the test path cannot be evaluated explicitly in this case.

We therefore use validated numerical computations with INTLAB \cite{Rump10} to obtain rigorous upper bounds.

We subdivide the parameter interval $[0,\pi/2]$ and use interval arithmetic to enclose the action over each subinterval.
To evaluate the potential term, we use the identity
\begin{equation*}
    \int_0^{2\pi}f(\cos(t+\phi))\,dt = 2\int_0^\pi f(\cos t)\,dt
\end{equation*}
and subdivide $[0,\pi]$ into smaller intervals.
The integrals are enclosed by interval arithmetic, and positivity of the squared mutual distances is verified on every subinterval.

Taking the largest of the resulting interval upper bounds yields a rigorous upper bound for the maximum of the action along the test path.
The results are summarized in Table \ref{tab:verified-numerics-5}.

\begin{table}[htbp]
    \centering
    \caption{Validated upper bounds for
    the minimax values when $N=5$}
    \label{tab:verified-numerics-5}
    \begin{tabular}{cccccc}
        \hline
        $k$ & $\omega$ & $h$
        & $\theta$ subdivisions
        & $t$ subdivisions
        & Upper bound \\
        \hline\hline
        1 & 1.5 & 0.5 & 512 & 2048
        & 8.6839 \\
        2 & 2.5 & 0.5 & 512 & 2048
        & 9.0787 \\
        \hline
    \end{tabular}
\end{table}

\section{Estimates for Collision Loops}
\label{sec:collision-estimate}

In this section, we derive lower bounds for the action of collision loops.
Following the binary decomposition technique of Chen \cite{Chen03}, we estimate the action by considering the contributions of individual pairs.
Since we work in three-dimensional space, Gordon's estimate \cite{Gordon77} does not directly provide a lower bound for pairs without collisions.
For these pairs, we instead use Jensen's inequality, following the approaches of \cite{DegiovanniGiannoni88, BarutelloTerracini04}.

\subsection{A collision estimate}

Set $M=(N-1)/2$.

\begin{lem}\label{lem:collision-estimate}
    Let $q_{\mathrm{col}} \in \mathcal{H} \setminus \hat{\mathcal{H}}$ be a collision loop.
    Without loss of generality, suppose that there exist $j_{\mathrm{col}}\in\{1,\ldots,M\}$ and $t_{\mathrm{col}}\in[0,2\pi)$ such that
    \begin{equation*}
        q_{\mathrm{col}}(t_{\mathrm{col}}) = q_{\mathrm{col}} (t_{\mathrm{col}}+j_{\mathrm{col}}\tau).
    \end{equation*}
    Suppose that $\alpha>0$ and $\mu_j > 0$ for $j\in\{1,\ldots,M\} \setminus \{j_{\mathrm{col}}\}$
    satisfy
    \begin{align*}
        \sum_{\substack{1\leq j\leq M\\ j\ne j_{\mathrm{col}}}} \mu_j \rho_{l,j}^2 &\leq (1-\alpha\rho_{l,j_{\mathrm{col}}}^2) (l-\omega)^2,\\
        \sum_{\substack{1\leq j\leq M\\ j\ne j_{\mathrm{col}}}}\mu_j\rho_{l,j}^2 &\leq (1-\alpha\rho_{l,j_{\mathrm{col}}}^2) l^2
    \end{align*}
    for every $l\in\mathbb{Z}\setminus N\mathbb{Z}$,
    where $\rho_{l,j} := |1-e^{ilj\tau}|=2\left|\sin\frac{lj\pi}{N}\right|.$
    Then
    \begin{equation*}
        \mathcal{A}_\omega(q_{\mathrm{col}}) \geq 3\pi\left( \alpha^{1/3} + \sum_{\substack{1\leq j\leq M\\ j\ne j_{\mathrm{col}}}}\mu_j^{1/3}\right).
    \end{equation*}
\end{lem}

\begin{proof}
    The conclusion is immediate if $\mathcal{A}_\omega(q_{\mathrm{col}}) = \infty$.
    We therefore assume that the action is finite.

    For $j=1,\ldots,M$, set
    \begin{equation*}
        r_j(t) := q_{\mathrm{col}}(t) - q_{\mathrm{col}}(t+j\tau).
    \end{equation*}
    Since $N$ is odd, the potential can be written as
    \begin{equation*}
        \mathcal{U}(q_{\mathrm{col}}) = \sum_{j=1}^M \int_0^{2\pi}\frac{dt}{|r_j(t)|}.
    \end{equation*}

    Write the planar and vertical components of $q_{\mathrm{col}}$ as
    \begin{align*}
        u(t) &= \sum_{l\in\mathbb{Z}\setminus N\mathbb{Z}} u_l e^{ilt},\\
        z(t) &= \sum_{l\in\mathbb{Z}\setminus N\mathbb{Z}} z_l e^{ilt}.
    \end{align*}
    Here the planar component is identified with a complex-valued function.

    By Parseval's identity,
    \begin{equation*}
        \mathcal{K}_\omega (q_{\mathrm{col}}) = \pi\sum_{l\in\mathbb{Z}\setminus N\mathbb{Z}} \left( (l-\omega)^2|u_l|^2 + l^2|z_l|^2 \right).
    \end{equation*}
    Moreover,
    \begin{equation*}
        \frac12\int_0^{2\pi} |\dot r_j-\omega\mathbb{J}r_j|^2 \,dt = \pi\sum_{l\in\mathbb{Z}\setminus N\mathbb{Z}} \rho_{l,j}^2 \left((l-\omega)^2|u_l|^2 + l^2|z_l|^2 \right),
    \end{equation*}
    and
    \begin{equation*}
        \frac12\int_0^{2\pi}|r_j|^2\,dt = \pi\sum_{l\in\mathbb{Z}\setminus N\mathbb{Z}} \rho_{l,j}^2(|u_l|^2 + |z_l|^2).
    \end{equation*}

    The assumptions on $\alpha$ and $\mu_j$ therefore imply
    \begin{equation*}
        \mathcal{K}_\omega (q_{\mathrm{col}}) \geq \frac{\alpha}{2} \int_0^{2\pi} |\dot r_{j_{\mathrm{col}}} - \omega\mathbb{J}r_{j_{\mathrm{col}}}|^2 \,dt + \sum_{\substack{1\leq j\leq M\\ j\ne j_{\mathrm{col}}}} \frac{\mu_j}{2} \int_0^{2\pi}|r_j(t)|^2\,dt.
    \end{equation*}

    We first estimate the contribution of the colliding pair.
    Define its relative position in the inertial frame by
    \begin{equation*}
        \tilde r(t) := R_z(-\omega t) r_{j_{\mathrm{col}}}(t).
    \end{equation*}
    Then
    \begin{equation*}
        |\tilde r| = |r_{j_{\mathrm{col}}}|,\qquad
        |\dot{\tilde r}| = |\dot r_{j_{\mathrm{col}}} -\omega \mathbb{J} r_{j_{\mathrm{col}}}|.
    \end{equation*}

    Shifting the integration interval and applying Gordon's estimate \cite{Gordon77}, we obtain
    \begin{equation*}
        \int_0^{2\pi} \left( \frac{\alpha}{2} |\dot{\tilde r}|^2 + \frac{1}{|\widetilde r|} \right)\,dt = \int_{t_{\mathrm{col}}}^{t_{\mathrm{col}}+2\pi} \left( \frac{\alpha}{2} |\dot{\widetilde r}|^2 + \frac{1}{|\widetilde r|} \right)\,dt \geq 3\pi\alpha^{1/3}.
    \end{equation*}

    For the remaining pairs, set
    \begin{equation*}
        I_j:= \int_0^{2\pi}|r_j(t)|^2\,dt.
    \end{equation*}
    By Jensen's inequality,
    \begin{equation*}
        \int_0^{2\pi}\frac{dt}{|r_j(t)|} \geq \frac{(2\pi)^{3/2}}{\sqrt{I_j}}.
    \end{equation*}
    Consequently,
    \begin{align*}
        \frac{\mu_j}{2} \int_0^{2\pi}|r_j(t)|^2\,dt + \int_0^{2\pi}\frac{dt}{|r_j(t)|}
        &\geq \frac{\mu_j}{2}I_j + \frac{(2\pi)^{3/2}}{\sqrt{I_j}}\\
        &\geq 3 \pi \mu_j^{1/3},
    \end{align*}
    where the last inequality follows by minimizing over $I_j>0$.

    Combining these estimates yields
    \begin{equation*}
        \mathcal{A}_\omega(q_{\mathrm{col}}) \geq 3\pi\left( \alpha^{1/3} + \sum_{\substack{1\leq j\leq M\\ j\ne j_{\mathrm{col}}}}\mu_j^{1/3} \right).
    \end{equation*}
    This completes the proof.
\end{proof}

\subsection{The case $N=3$}

\begin{cor}\label{cor:col-estimate-3}
    Suppose that $N=3$.
    Then every collision loop $q_{\mathrm{col}}\in \mathcal{H}\setminus\hat{\mathcal{H}}$ satisfies
    \begin{equation*}
        \mathcal{A}_\omega(q_{\mathrm{col}}) \geq 3^{2/3}\pi.
    \end{equation*}
\end{cor}

\begin{proof}
    This follows directly from Lemma \ref{lem:collision-estimate}.
    Since $N=3$, we have $M=1$ and $j_{\mathrm{col}}=1$.
    Moreover,
    \begin{equation*}
        \rho_{l,1} = 2\left|\sin\frac{l\pi}{3}\right| = \sqrt{3}
    \end{equation*}
    for every $l\in\mathbb{Z}\setminus3\mathbb{Z}$.
    Thus, the assumptions of Lemma \ref{lem:collision-estimate} are satisfied with $\alpha=1/3$.
    Consequently,
    \begin{equation*}
        \mathcal{A}_\omega(q_{\mathrm{col}}) \geq 3\pi\left(\frac13\right)^{1/3} = 3^{2/3}\pi.
    \end{equation*}
\end{proof}

\subsubsection{Proof of Theorem \ref{thm:main-N3}}

By Corollary \ref{cor:loc-min-N3} and Proposition \ref{prop:minimax-convergence}, for every $\omega\in(1,2)$, there exists a weak critical point $q^0$ satisfying
\begin{equation*}
    \mathcal{A}_\omega(q^0)\leq c^0.
\end{equation*}

By Proposition \ref{prop:minimax-upper-N3} and Corollary \ref{cor:col-estimate-3}, every collision loop $q_{\mathrm{col}}$ satisfies
\begin{equation*}
    \mathcal{A}_\omega(q_{\mathrm{col}}) \geq 3^{2/3}\pi,
\end{equation*}
whereas
\begin{equation*}
    c^0 \leq \pi\left[ \frac32\left(\sigma^2 + \sqrt{\sigma^4+18\sigma^2+9} \right) \right]^{1/3}, \qquad \sigma=2\omega-3.
\end{equation*}

The inequality
\begin{equation*}
    \pi\left[ \frac32\left( \sigma^2 + \sqrt{\sigma^4+18\sigma^2+9} \right) \right]^{1/3} <3^{2/3}\pi
\end{equation*}
is equivalent to
\begin{equation*}
    \sigma^2<\frac9{10},
\end{equation*}
or, equivalently,
\begin{equation*}
    \frac{30-3\sqrt{10}}{20} <\omega< \frac{30+3\sqrt{10}}{20}.
\end{equation*}

For such $\omega$, we therefore have
\begin{equation*}
    \mathcal{A}_\omega(q^0) \leq c^0 < 3^{2/3}\pi.
\end{equation*}
If $q^0$ had a collision, Corollary \ref{cor:col-estimate-3} would imply
\begin{equation*}
    \mathcal{A}_\omega(q^0) \geq3^{2/3}\pi,
\end{equation*}
a contradiction.

Hence $q^0$ is collision-free.
Consequently, the corresponding generalized solution is a classical collision-free solution.

\subsection{The case $N=5$}

We now consider the case $N=5$.
Set
\begin{equation*}
    a := 4\sin^2\frac{\pi}{5} =\frac{5-\sqrt5}{2}, \qquad b := 4\sin^2\frac{2\pi}{5} = \frac{5+\sqrt5}{2}.
\end{equation*}
For $\omega \in (0,5)$, define
\begin{align*}
    d_1(\omega) &:= \min_{\ell\equiv\pm1\pmod5} \min\{|\ell|,|\ell-\omega|\},\\
    d_2(\omega) &:= \min_{\ell\equiv\pm2\pmod5} \min\{|\ell|,|\ell-\omega|\},
\end{align*}
where the minima are taken over integers in the indicated residue classes.
These functions are explicitly given by
\begin{align*}
    d_1(\omega) &=
    \begin{cases}
        |1-\omega|,&0<\omega\leq2,\\
        1,&2\leq\omega\leq3,\\
        |4-\omega|,&3\leq\omega<5,
    \end{cases}\\
    d_2(\omega) &=
    \begin{cases}
        |2-\omega|,&0<\omega\leq5/2,\\
        |3-\omega|,&5/2\leq\omega<5.
    \end{cases}
\end{align*}
For $\ell\in\mathbb{Z}\setminus5\mathbb{Z}$, we have
\begin{align*}
    \rho_{\ell,1}^2 &=
    \begin{cases}
        a,&\ell\equiv\pm1\pmod5,\\
        b,&\ell\equiv\pm2\pmod5,
    \end{cases}\\
    \rho_{\ell,2}^2 &=
    \begin{cases}
        b,&\ell\equiv\pm1\pmod5,\\
        a,&\ell\equiv\pm2\pmod5.
    \end{cases}
\end{align*}

Suppose that a collision occurs for a pair with time shift $j_{\mathrm{col}}\tau$,
where $j_{\mathrm{col}}\in\{1,2\}$.
For $0<\alpha<b^{-1}$, define
\begin{align*}
    \mu_1(\alpha,\omega) &:=
    \min\left\{
        \frac{(1-a\alpha)d_1(\omega)^2}{b},
        \frac{(1-b\alpha)d_2(\omega)^2}{a}
    \right\},\\
    \mu_2(\alpha,\omega) &:=
    \min\left\{
        \frac{(1-b\alpha)d_1(\omega)^2}{a},
        \frac{(1-a\alpha)d_2(\omega)^2}{b}
    \right\}.
\end{align*}

These choices satisfy the assumptions of Lemma \ref{lem:collision-estimate}.
Consequently, if $j_{\mathrm{col}}=1$, then
\begin{equation*}
    \mathcal{A}_\omega(q_{\mathrm{col}}) \geq 3\pi\left( \alpha^{1/3} + \mu_1(\alpha,\omega)^{1/3}\right),
\end{equation*}
while if $j_{\mathrm{col}}=2$, then
\begin{equation*}
    \mathcal{A}_\omega(q_{\mathrm{col}}) \geq 3\pi\left( \alpha^{1/3} + \mu_2(\alpha,\omega)^{1/3}\right).
\end{equation*}
Thus, we consider the minimum of the maxima of the two functions
\begin{equation*}
    \alpha^{1/3} + \mu_j(\alpha, \omega)^{1/3}\qquad j=1,2
\end{equation*}
over $0 < \alpha < b^{-1}$.

We use the following elementary result.

\begin{prop}\label{prop:elementary}
    Let $c_1,c_2>0$, and define
    \begin{equation*}
        f(x) := x^{1/3} + \left( \frac{1-c_2x}{c_1} \right)^{1/3}, \qquad 0<x<c_2^{-1}.
    \end{equation*}
    Then
    \begin{equation*}
        \max_{0<x<c_2^{-1}}f(x) = \left( \frac{1}{\sqrt{c_1}} + \frac{1}{\sqrt{c_2}} \right)^{2/3},
    \end{equation*}
    and the maximum is attained at
    \begin{equation*}
        x_* = \frac{\sqrt{c_1}}{c_2(\sqrt{c_1}+\sqrt{c_2})}.
    \end{equation*}
\end{prop}

\begin{proof}
    Setting $t=c_2x\in(0,1)$,we obtain
    \begin{equation*}
        f(x) = c_2^{-1/3}t^{1/3} + c_1^{-1/3}(1-t)^{1/3} =:g(t).
    \end{equation*}
    Differentiation gives
    \begin{align*}
        g'(t) &= \frac13c_2^{-1/3}t^{-2/3} -\frac13c_1^{-1/3} (1-t)^{-2/3},\\
        g''(t) &= -\frac29c_2^{-1/3}t^{-5/3} -\frac29c_1^{-1/3} (1-t)^{-5/3}<0.
    \end{align*}
    Thus $g$ has a unique maximum, attained at
    \begin{equation*}
        t_*= \frac{\sqrt{c_1}}{ \sqrt{c_1}+\sqrt{c_2}}.
    \end{equation*}
    Substituting $t_*$ yields the desired formulas.
\end{proof}

\subsubsection{The case $\omega=3/2$}

Since
\begin{equation*}
    d_1(3/2)=d_2(3/2)=\frac12,
\end{equation*}
we have
\begin{align*}
    \mu_1(\alpha,3/2)&=\mu_2(\alpha,3/2) = \min\left\{ \frac{1-a\alpha}{4b}, \frac{1-b\alpha}{4a} \right\}.
\end{align*}
The two expressions are equal precisely when $\alpha=1/5$.
Hence
\begin{align*}
    \min\left\{ \frac{1-a\alpha}{4b}, \frac{1-b\alpha}{4a} \right\}
    =
    \begin{cases}
        \dfrac{1-a\alpha}{4b}, &0<\alpha\leq1/5,\\
        \dfrac{1-b\alpha}{4a}, &1/5\leq\alpha<b^{-1}.
    \end{cases}
\end{align*}

By Proposition \ref{prop:elementary}, the unconstrained maximizing points of the two corresponding functions are
\begin{align*}
    \alpha_1 &= \frac{2\sqrt b}{ a(2\sqrt b+\sqrt a)} = \frac{5-\sqrt5}{5} > \frac15,\\
    \alpha_2 &= \frac{2\sqrt a}{ b(2\sqrt a+\sqrt b)} =\frac{3-\sqrt5}{5} < \frac15.
\end{align*}
Therefore, the first branch is increasing up to $\alpha=1/5$, and the second branch is decreasing from $\alpha=1/5$.
The maximum is thus attained at $\alpha=1/5$.

Since
\begin{equation*}
    \mu_1(1/5,3/2) = \mu_2(1/5,3/2) =\frac1{20},
\end{equation*}
Lemma \ref{lem:collision-estimate} implies that every collision loop satisfies
\begin{equation*}
    \mathcal{A}_{3/2}(q_{\mathrm{col}}) \geq 3\pi\left( \frac1{\sqrt[3]{5}} +\frac1{\sqrt[3]{20}} \right) = 8.98376147\ldots.
\end{equation*}

\subsubsection{The case $\omega=5/2$}

Since
\begin{equation*}
    d_1(5/2)=1, \qquad d_2(5/2)=\frac12,
\end{equation*}
we have
\begin{align*}
    \mu_1(\alpha,5/2) &= \min\left\{\frac{1-a\alpha}{b}, \frac{1-b\alpha}{4a}\right\}\\
    \mu_2(\alpha,5/2) &= \min\left\{\frac{1-b\alpha}{a}, \frac{1-a\alpha}{4b} \right\},
\end{align*}
First, suppose that $j_{\mathrm{col}}=1$.
For $0<\alpha<b^{-1}$,
\begin{equation*}
    \frac{1-b\alpha}{4a} \leq \frac{1-a\alpha}{b}.
\end{equation*}
Thus
\begin{equation*}
    \mu_1(\alpha,5/2) = \frac{1-b\alpha}{4a}.
\end{equation*}
By Proposition \ref{prop:elementary},
\begin{align*}
    3\pi\max_{0<\alpha<b^{-1}}\left( \alpha^{1/3} + \mu_1(\alpha,5/2)^{1/3} \right) = 3\pi\left( \frac1{2\sqrt a} +\frac1{\sqrt b}\right)^{2/3} = 9.11469228\ldots.
\end{align*}

Next, suppose that $j_{\mathrm{col}}=2$.
The two expressions defining $\mu_2(\alpha,5/2)$ are equal at
\begin{equation*}
    \alpha_* := \frac{4b-a}{4b^2-a^2} = \frac{3\sqrt5-1}{22}.
\end{equation*}
Consequently,
\begin{align*}
    \mu_2(\alpha,5/2) &=
    \begin{cases}
        \dfrac{1-a\alpha}{4b}, &0<\alpha\leq\alpha_*,\\
        \dfrac{1-b\alpha}{a}, &\alpha_*\leq\alpha<b^{-1}.
    \end{cases}
\end{align*}

By Proposition \ref{prop:elementary}, the unconstrained maximizing points of the corresponding branches are
\begin{align*}
    \frac{2\sqrt b}{a(2\sqrt b+\sqrt a) } &= \frac{5-\sqrt5}{5} > \alpha_*,\\
    \frac{\sqrt a}{b(\sqrt a+\sqrt b)} &= \frac{5-2\sqrt5}{5} < \alpha_*. 
\end{align*}
It follows that the maximum is attained at $\alpha=\alpha_*$.
Hence
\begin{align*}
    3\pi\max_{0<\alpha<b^{-1}} \left( \alpha^{1/3} +\mu_2(\alpha,5/2)^{1/3}\right) &= 3\pi\left(\alpha_*^{1/3} + \left( \frac{1-a\alpha_*}{4b} \right)^{1/3} \right)\\
    &= 3\pi\left[ \left( \frac{3\sqrt5-1}{22} \right)^{1/3} + \left( \frac{25-9\sqrt5}{110} \right)^{1/3}\right]\\
    &=9.34659515\ldots.
\end{align*}

Taking the smaller of the two bounds, we conclude that every collision loop satisfies
\begin{equation*}
    \mathcal{A}_{5/2}(q_{\mathrm{col}}) \geq 3\pi\left( \frac1{2\sqrt a} + \frac1{\sqrt b} \right)^{2/3} = 9.11469228\ldots.
\end{equation*}

\subsubsection{Proof of Theorem \ref{thm:main-N5}}

\begin{proof}
    As in the proof of Theorem \ref{thm:main-N3}, Table \ref{tab:verified-numerics-5} and the preceding collision estimates show that
    \begin{equation*}
        c^0 < \inf_{q_{\mathrm{col}} \in \mathcal{H}\setminus\hat{\mathcal{H}}} \mathcal{A}_\omega(q_{\mathrm{col}})
    \end{equation*}
    for $\omega=3/2$ and $\omega=5/2$.

    Since the upper and lower bounds depend continuously on $\omega$, these strict inequalities remain valid for $\omega$ in sufficiently small neighborhoods of $3/2$ and $5/2$.
    The strict local minimality conditions also persist in these neighborhoods.

    By Theorem \ref{thm:main-generalilzed}, there exists a non-circular generalized solution corresponding to a weak critical point $q^0$ satisfying
    \begin{equation*}
        \mathcal{A}_\omega(q^0)\leq c^0.
    \end{equation*}
    The preceding strict inequality implies that $q^0$ is collision-free.
    Hence $q^0$ is a classical critical point at the mountain-pass level $c^0$.

    Finally, consider the transformation
    \begin{equation*}
        \tilde q(t) := R_z(5t)q(-t).
    \end{equation*}
    A direct computation shows that
    \begin{equation*}
        \mathcal{A}_{5-\omega}(\tilde q) = \mathcal{A}_\omega(q).
    \end{equation*}
    Moreover, this transformation maps a circular solution with winding number $l$ to one with winding number $5-l$.

    Therefore, a mountain-pass solution between $L_1^0$ and $L_2^0$ for a rotation rate $\omega$ corresponds to a mountain-pass solution between $L_3^0$ and $L_4^0$ for the rotation rate $5-\omega$.
    In particular, the existence result near $\omega=3/2$ also yields the corresponding result near $\omega=7/2$.
\end{proof}

\section{Numerical Results}\label{sec:numerics}

In this section, we present numerical approximations of mountain-pass solutions.

We first discretize the action functional $\mathcal{A}_\omega$ by truncating the Fourier
series of $q\in\mathcal{H}$. 
We start from a path connecting the two circular solutions $L_k^0$ and $L_{k+1}^0$, which is constructed as a test path in Section \ref{sec:minimax-estimate}.
Then, we numerically deform the path using gradient descent while keeping its endpoints fixed.
We then use the point of maximal action along the resulting path as an initial guess to find a critical point of the discretized action functional by minimizing the squared norm of $\nabla A_\omega$ using the least-squares method.

\begin{figure}[htbp]
    \centering
    \includegraphics[width=0.9\linewidth]{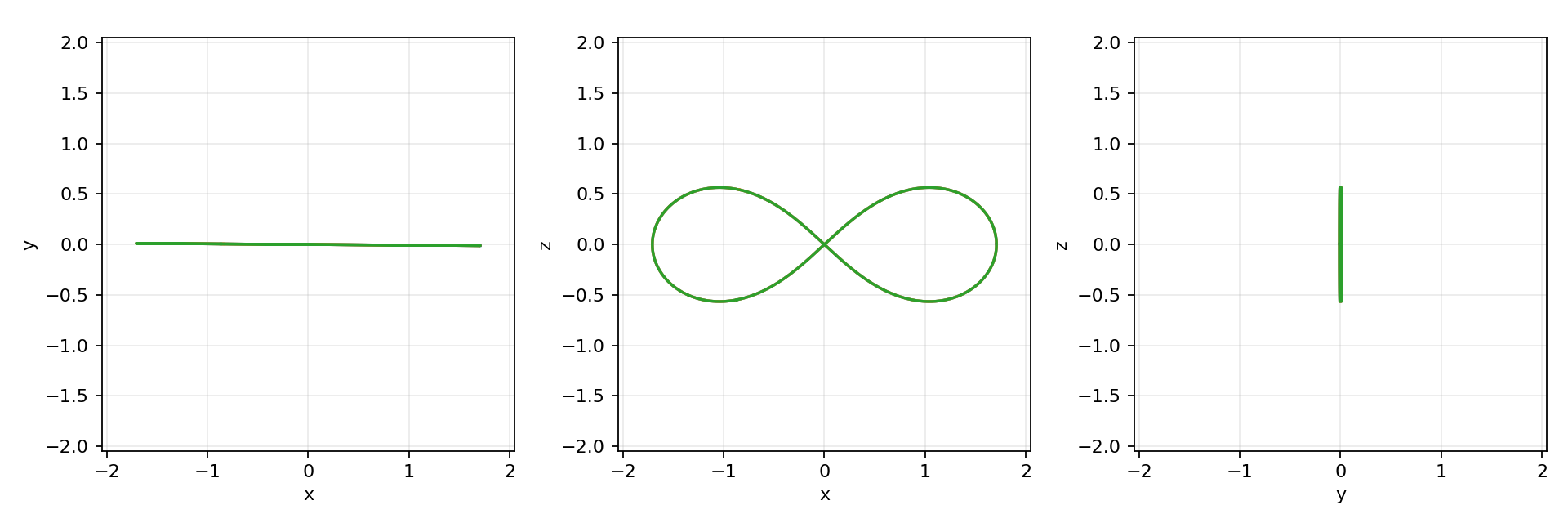}

    \par\vspace{5mm}

    \includegraphics[width=0.9\linewidth]{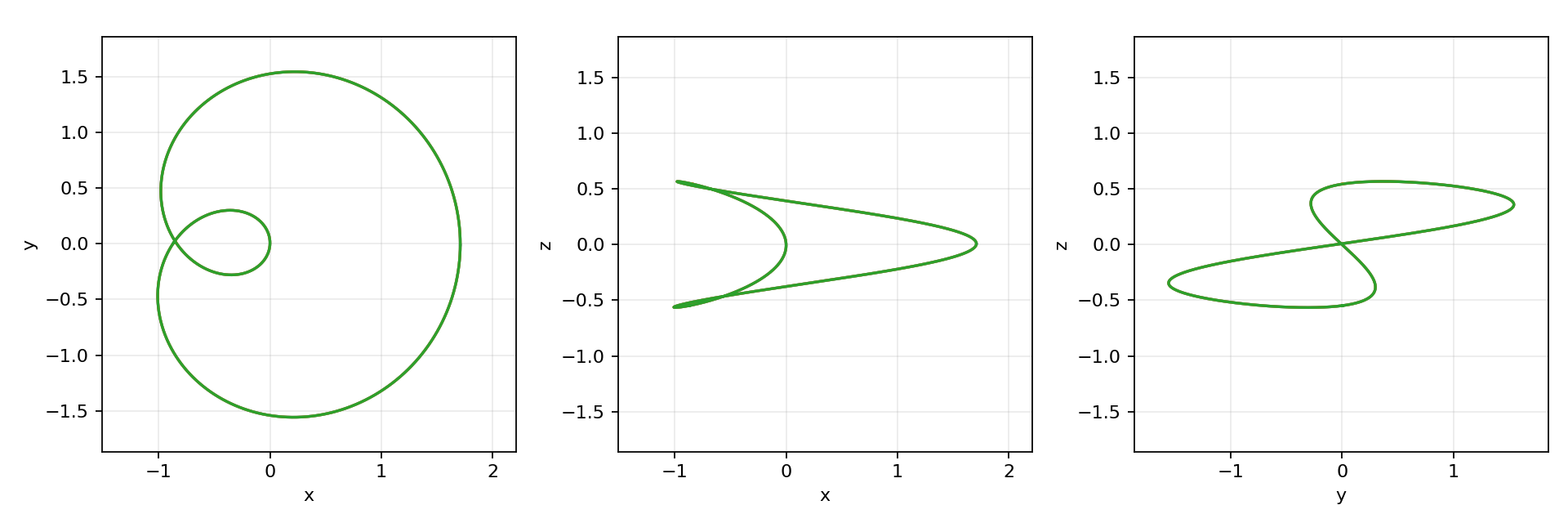}
    \caption{Mountain pass solution in the inertial frame (top) and in the rotating frame (bottom) when $N=3, k=1, \omega=1.5$.}
    \label{fig:n3}
\end{figure}

\begin{figure}[htbp]
    \centering
    \includegraphics[width=0.9\linewidth]{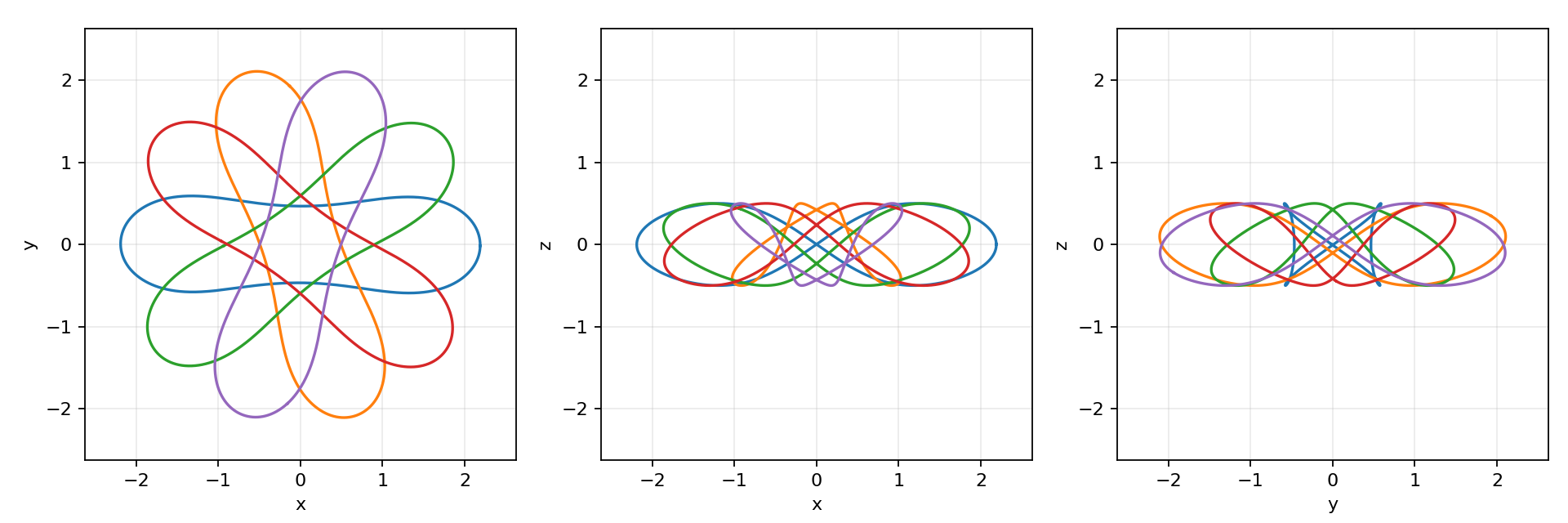}

    \par\vspace{5mm}

    \includegraphics[width=0.9\linewidth]{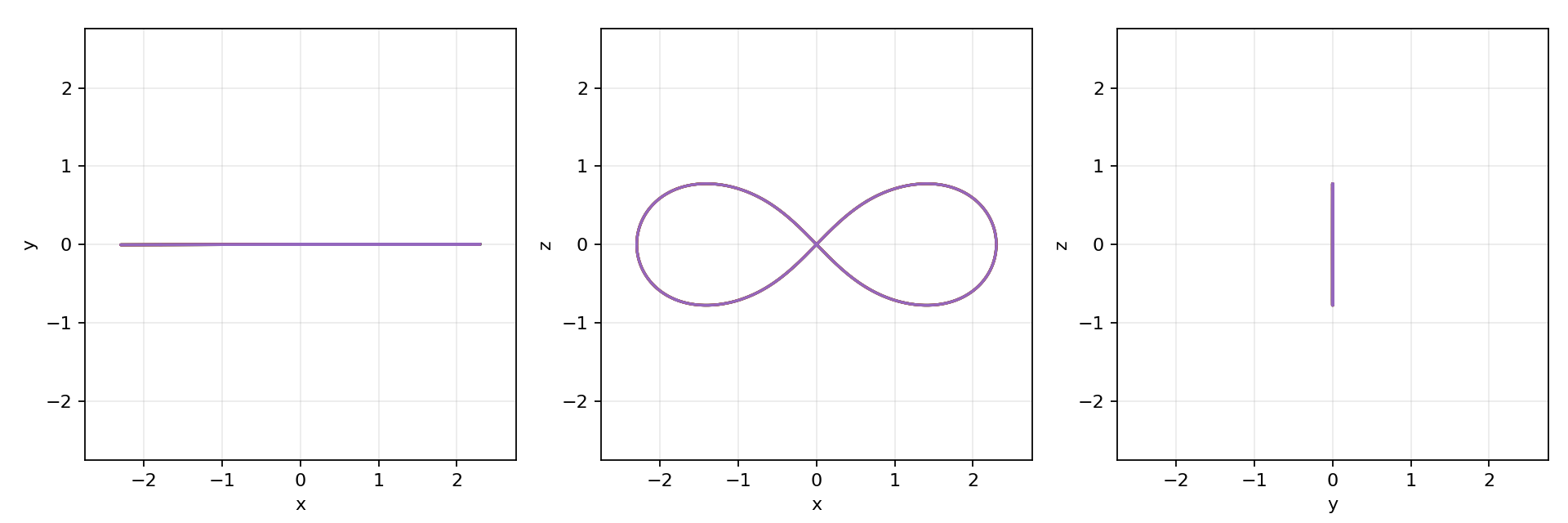}
    \caption{Mountain pass solution to the five-body problem in the inertial frame $k=1,\omega=1.5$ (top) and $k=2, \omega=2.5$ (bottom).}
    \label{fig:n5}
\end{figure}

When $N=3$ and $\omega=3/2$, the numerically obtained solution shown in Figure \ref{fig:n3} appears to coincide with the classical figure-eight choreography lying in the $xz$-plane in the inertial frame. 
Its minimal period is $4\pi$, twice the relative period $2\pi$ in the rotating frame.
Theorem \ref{thm:main-N3} establishes the existence of solutions for $\omega$ in an interval containing $3/2$.
Our numerical results suggest that these solutions belong to the $\Gamma_2$-family
of rotating figure-eight solutions studied by Chenciner, F\'ejoz, and Montgomery \cite{ChencinerFejozMontgomery05}.
However, our variational argument does not establish a continuous family of solutions or rigorously identify the obtained solutions with the $\Gamma_2$-family.
In particular, even the planarity of the solution at $\omega=3/2$ has not been proved analytically.
In Figure \ref{fig:n5}, we show the obtained solutions for $N=5$.
In particular, for $\omega = 5/2$, the solution appears to be figure-eight-shaped as in the case $N=3$.

\begin{figure}[htbp]
    \centering
    \includegraphics[width=0.38\linewidth]{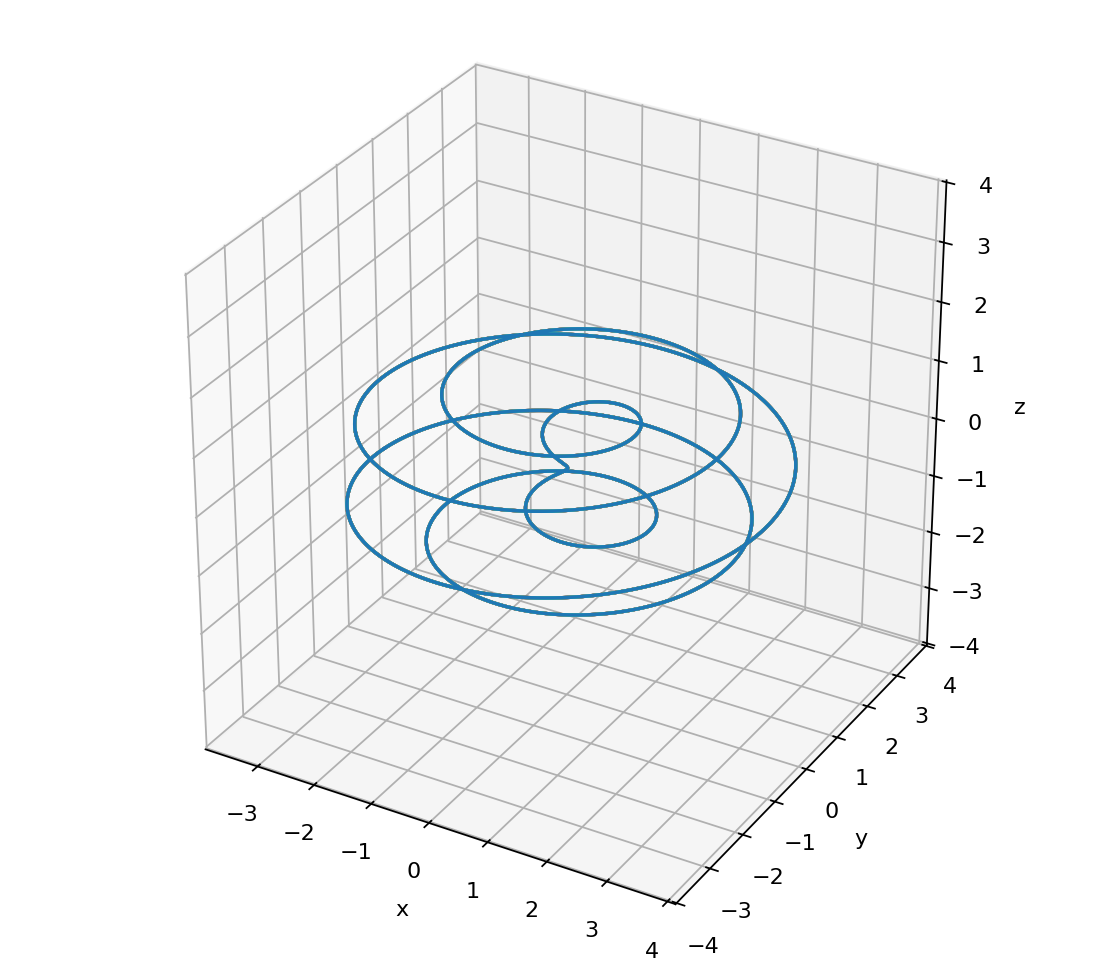}
    \includegraphics[width=0.38\linewidth]{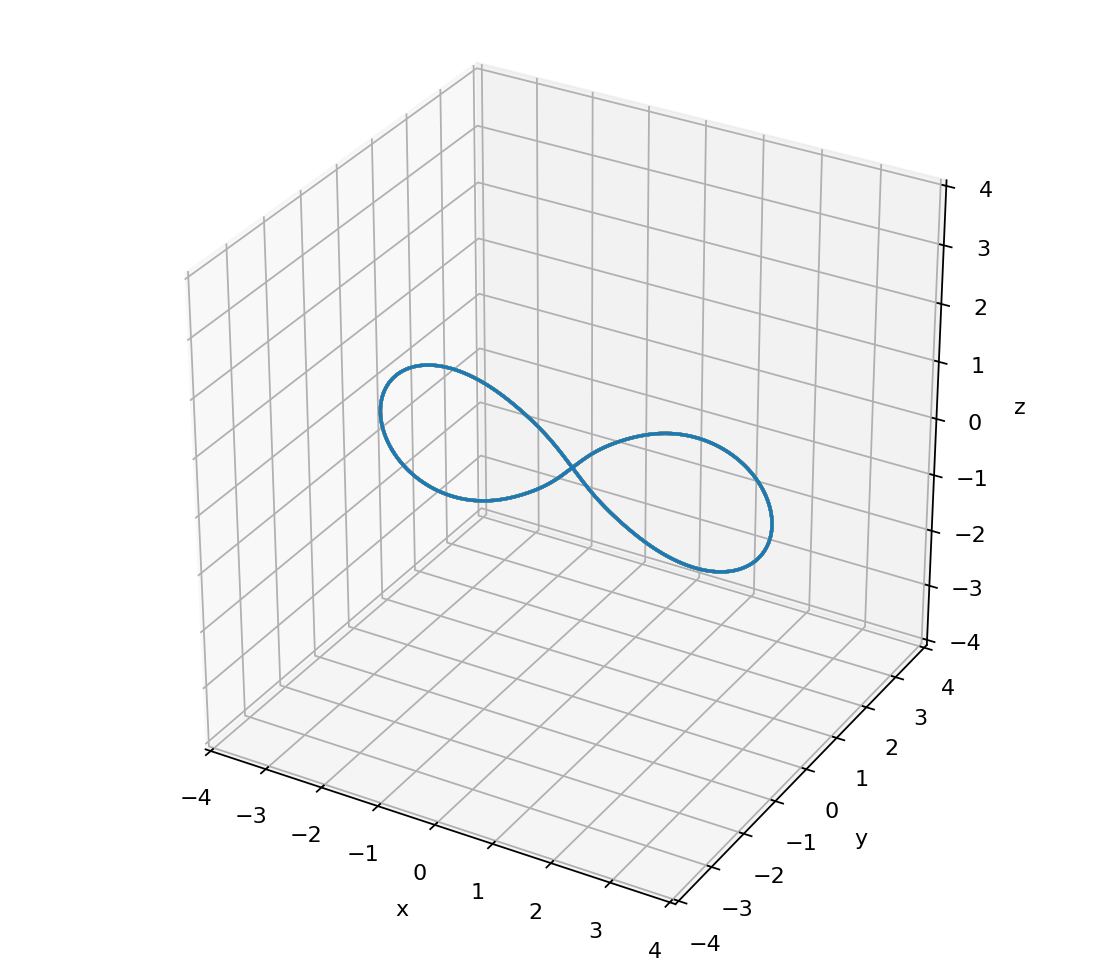}
    \includegraphics[width=0.38\linewidth]{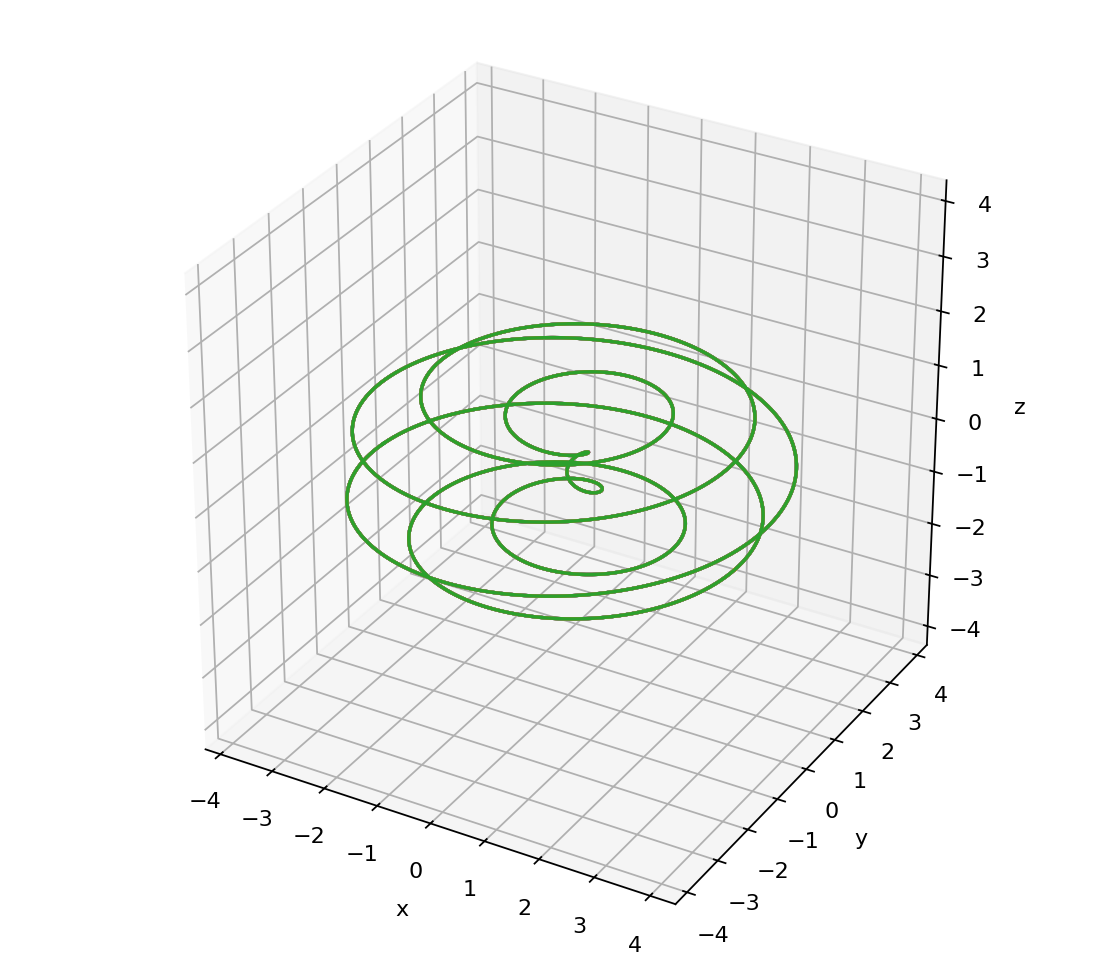}
    \includegraphics[width=0.38\linewidth]{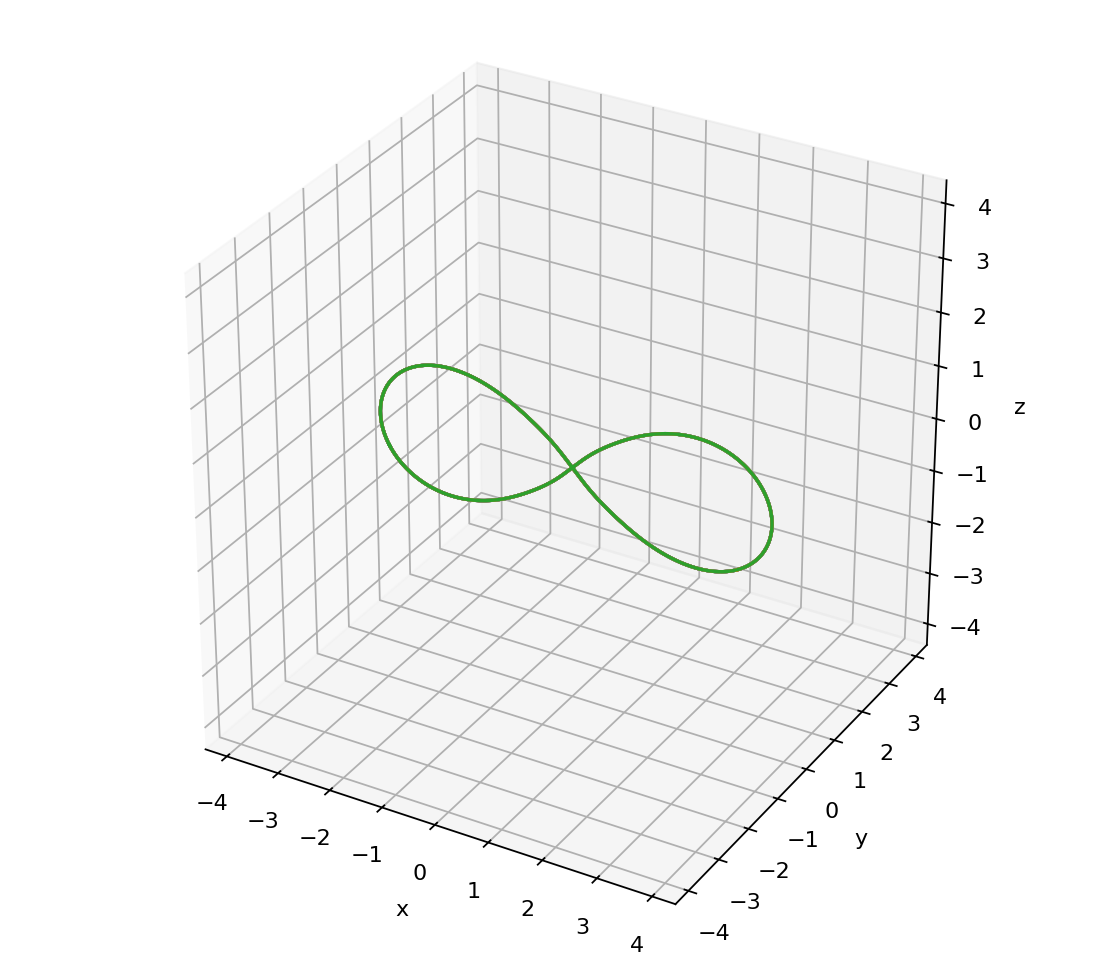}
    \caption{Mountain pass solutions for $N=11$ (top) and $N=13$ (bottom) in the rotating frame (left) and in the inertial frame (right).}
    \label{fig:figure-eight}
\end{figure}

For general odd $N$, by Corollary \ref{cor:half-angular} and Theorem \ref{thm:main-generalilzed}, we obtain generalized solutions when $\omega=N/2$.
Our numerical experiments (Figure \ref{fig:figure-eight}) suggest that the solutions appears to figure-eight-shaped choreographies in the $xz$-plane.
The existence of collision-free choreographies with figure-eight-type symmetries for odd numbers of bodies is already known from the work of Ferrario and Terracini \cite{FerrarioTerracini04}.

The mountain-pass version of the level estimate developed in this paper does not establish collision-freeness for all the generalized solutions obtained in Theorem 1.7.
To overcome this difficulty, it may be necessary to develop a mountain-pass version of the local deformation method or Marchal's theorem \cite{Marchal02,Chenciner02}. 
Moreover, the mountain-pass property of the figure-eight solutions give rise to the questions of whether mountain-pass solutions can be obtained by minimizing the action and whether there exists a genuine saddle point of the action.
Addressing these questions may contribute to the further development of minimax methods for the $N$-body problem.

\begin{figure}[htbp]
    \centering
    \includegraphics[width=0.38\linewidth]{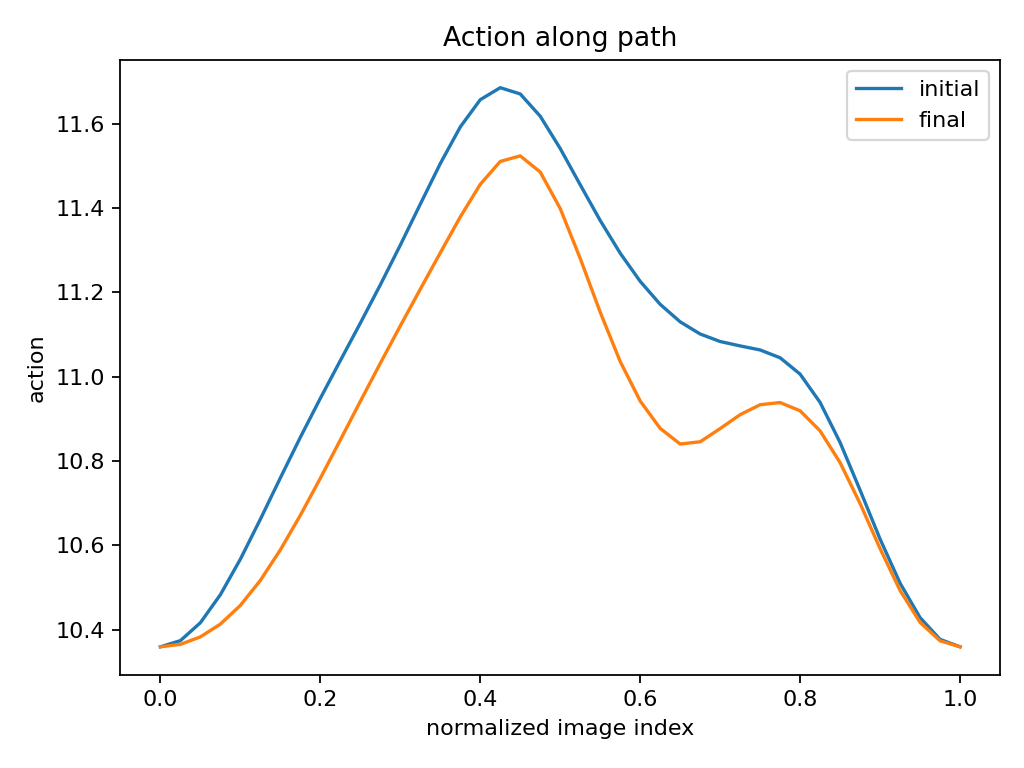}
    \includegraphics[width=0.38\linewidth]{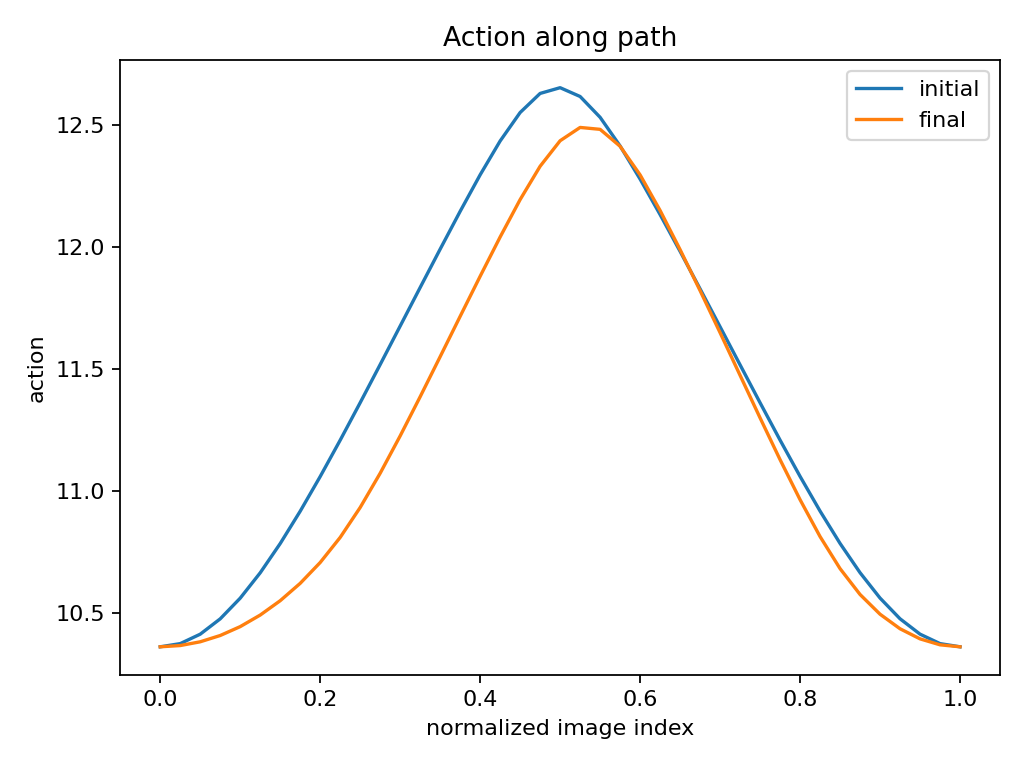}
    \caption{Action profiles along the initial path and the path obtained after gradient descent between the two circular solutions for $N=7$. The left is $(\omega,k)=(2.5,2)$ and the right is $(\omega,k)=(3.5,3)$. }
    \label{fig:action-profile}
\end{figure}

Figure \ref{fig:action-profile} compares the action profiles along the initial and final paths.
For some half-integer rotation rates $\omega=k+1/2\neq N/2$ satisfying \eqref{eq:local-min} for $l=k,k+1$, the final paths exhibit additional local maxima and minima. 
In contrast, no such additional extrema were observed in our computations for $\omega=N/2$.
These observations suggest the possible existence of further critical points of the action functional, and hence additional relative choreographies beyond those established in this paper.

\appendix

\section{Local Minimality of Circular Solutions} \label{sec:lem-proof}

\subsection{Preliminaries}

Throughout this section, we assume that $\omega\notin\mathbb{Z}$.
By Proposition \ref{prop:coercivity}, the action functional
$\mathcal{A}_\omega$ is coercive on $\hat{\mathcal{H}}$.
A uniformly rotating regular $N$-gon corresponds to a circular
trajectory in $\hat{\mathcal{H}}$.

Let $k\in\{1,\ldots,N-1\}$ be coprime to $N$, and set
$\delta=\omega-k$.

We first recall the radius and the action of the circular solution.

\begin{lem}
    Let $k \in \{1, \cdots, N-1\}$ be coprime to $N$.
    Then the circular trajectory
    \begin{equation*}
        q^{(k)}(t)
        =R_{\omega,k}(\cos kt,\sin kt,0),
    \end{equation*}
    where
    \begin{equation*}
        R_{\omega,k} =\left(\frac{S_N}{2\delta^2}\right)^{1/3},\qquad
        S_N = \sum_{j=1}^{N-1}\frac{1}{|1-e^{ij\tau}|} = \sum_{j=1}^{N-1}\frac{1}{2\left| \sin \frac{j\tau}{2}\right|} = \sum_{j=1}^{N-1}\frac{1}{2\sin(j\pi/N)},
    \end{equation*}
    is a critical point of $\mathcal{A}_\omega$ on
    $\hat{\mathcal{H}}$.
    Moreover, its action is given by
    \begin{equation}\label{eq:circ-action}
        \mathcal{A}_\omega(q^{(k)}) = \frac{3\pi S_N}{2R_{\omega,k}} = 2^{-2/3}3\pi|\delta|^{2/3}S_N^{2/3}.
    \end{equation}
\end{lem}

\begin{proof}
    Let us consider a circular trajectory $\bar{q}_R^{(k)}(t)=R (\cos k t, \sin kt, 0)$ with winding number $k$.
    Since 
    \begin{equation*}
        \mathcal{A}_\omega(\bar{q}_R^{(k)}) = \frac12 \int_0^{2\pi} R^2\delta^2 + \frac{S_N}{R}\, dt = \pi R^2\delta^2 + \frac{\pi S_N}{R},
    \end{equation*}
    we obtain $R_{\omega,k}$ from the derivative of the action with respect to $R$.
    The action of $q^{(k)}$ can be obtained by a straight-forward calculation.
\end{proof}

\subsection{Proof of Lemma \ref{lem:local-min}}

We now investigate the second variation of
$\mathcal{A}_\omega$ at $q^{(k)}$.
Since $\mathcal{A}_\omega$ is invariant under time translations,
the second variation has a zero direction tangent to the
$S^1$-orbit of $q^{(k)}$.
We shall show that the condition in \eqref{eq:local-min}
is equivalent to the positive definiteness of the second
variation modulo this one-dimensional symmetry.

Let $\eta$ be a variation at $q^{(k)}$.
We decompose it as $\eta=(\xi,\zeta)$, where $\xi$ is the variation in the $xy$-plane and
$\zeta$ is the variation in the $z$-direction.
We identify the $xy$-plane with $\mathbb{C}$.
Then the second variations of the kinetic and potential
parts are
\begin{align*}
    D^2 \mathcal{K}_\omega(q^{(k)})[\eta,\eta] & = \int_0^{2\pi} |\dot \eta - \omega \mathbb{J} \eta|^2\,dt\\
    D^2\mathcal{U}(q^{(k)})[\eta,\eta] &= \frac12 \sum_{j=1}^{N-1} \int_0^{2\pi} \left(\frac{3 \langle \Delta_jq^{(k)}, \Delta_j \eta \rangle^2 }{|\Delta_j q^{(k)}|^5 } - \frac{|\Delta_j \eta|^2}{|\Delta_j q^{(k)}|^3} \right) \,dt
\end{align*}
where
\begin{equation*}
    \Delta_j f(t) := f(t) - f(t + j\tau),\qquad j=1,\cdots,N-1.
\end{equation*}
Let 
\begin{align*}
    \rho_{r,j} &:= |1 - e^{irj\tau}| = 2\left|\sin \frac{rj\tau}{2}\right| = 2\left| \sin \frac{rj\pi}{N} \right|, \qquad r \in \mathbb{Z},\\
    e_{k,j}(t) &:= \frac{\Delta_j q^{(k)}(t)}{|\Delta_jq^{(k)}(t)|} = -i\, \mathrm{sgn}\left(\sin \frac{kj\tau}{2}\right) e^{ik(t + j\tau/2)}.
\end{align*}

Consequently,
\begin{align*}
    D^2 \mathcal{K}_\omega(q^{(k)})[\eta,\eta] &= \int_0^{2\pi} \left(|\dot \xi - \omega i \xi|^2 + |\dot \zeta|^2 \right)\, dt\\
    D^2 \mathcal{U}(q^{(k)})[\eta,\eta] &= \frac12 \sum_{j=1}^{N-1}\int_0^{2\pi} \left(\frac{3 \langle \Delta_jq^{(k)}, \Delta_j \xi \rangle^2 }{R_{\omega,k}^5 \rho_{k,j}^5 } - \frac{|\Delta_j \xi|^2}{R_{\omega,k}^3 \rho_{k,j}^3} - \frac{|\Delta_j\zeta|^2}{R_{\omega,k}^3 \rho_{k,j}^3} \right) \,dt\\
    &=\frac{1}{2R_{\omega,k}^3} \sum_{j=1}^{N-1} \frac{1}{\rho_{k,j}^3} \int_0^{2\pi} \left( 3 \langle e_{k,j},\Delta_j \xi \rangle^2 - |\Delta_j \xi|^2 - |\Delta_j \zeta|^2 \right) \,dt.
\end{align*}

We expand the variations into Fourier series:
\begin{equation*}
    \xi = \sum_{l \in \mathbb{Z} \setminus N \mathbb{Z}} \xi_l e^{ilt}, \qquad \zeta = \sum_{l \in \mathbb{Z} \setminus N \mathbb{Z}} \zeta_l e^{ilt},
\end{equation*}
where $\xi_l\in\mathbb{C}$, while
$\zeta_{-l}=\overline{\zeta_l}$ because $\zeta$ is real-valued.
The Fourier modes in $N\mathbb{Z}$ are absent due to the center-of-mass constraint.

Then,
\begin{align*}
    \Delta_j\xi(t) &= \sum_{l \in \mathbb{Z} \setminus N\mathbb{Z}} (1-e^{ilj\tau})\xi_l e^{ilt} = \sum_{l \in \mathbb{Z} \setminus N\mathbb{Z}} -2i \sin \frac{lj\tau}{2} \xi_l e^{il(t + j\tau/2)},\\
    \Delta_j\zeta(t) &= \sum_{l \in \mathbb{Z} \setminus N\mathbb{Z}} (1- e^{ilj\tau})\zeta_l e^{ilt}= \sum_{l \in \mathbb{Z} \setminus N\mathbb{Z}} -2i \sin \frac{lj\tau}{2} \zeta_l e^{il(t + j\tau/2)}.
\end{align*}
we obtain 
\begin{align*}
    D^2 \mathcal{K}_\omega (q^{(k)})[\eta, \eta] &= 2\pi \sum_{l \in \mathbb{Z} \setminus N\mathbb{Z}} ((l-\omega)^2|\xi_l|^2 + l^2 |\zeta_l|^2) \\
    D^2 \mathcal{U}(q^{(k)})[\eta, \eta] &= \frac{1}{2R_{\omega,k}^3} \sum_{j=1}^{N-1} \frac{1}{\rho_{k,j}^3} \Bigg( \int_0^{2\pi} \left( 3 \langle e_{k,j}(t),\Delta_j \xi(t) \rangle^2 \right) \,dt\\
     &\hspace{10em} - 2\pi \sum_{l \in \mathbb{Z} \setminus N\mathbb{Z}} \rho_{l,j}^2 (|\xi_l|^2 + |\zeta_l|^2) \Bigg).
\end{align*}
Moreover,
\begin{align*}
    \int_0^{2\pi} \langle e_{k,j}(t), \Delta_j\xi(t) \rangle^2\,dt
    =&\int_0^{2\pi} \left[\mathrm{Re} \left(\sum_{l\in\mathbb{Z} \setminus N\mathbb{Z}} 2  \sin \frac{lj\tau}{2} \xi_l e^{i(l-k)(t + j\tau/2)}  \right)\right]^2 \,dt\\
    =& \int_0^{2\pi} \left[ \sum_{l \in \mathbb{Z} \setminus N\mathbb{Z}} \sin \frac{lj\tau}{2} \left(\xi_l e^{i(l-k)(t+j\tau/2)} + \bar{\xi}_le^{-i(l-k)(t+j\tau/2)} \right) \right]^2 \, dt\\
    =& 4 \pi  \sum_{l \in \mathbb{Z} \setminus N\mathbb{Z}} |\xi_{l}|^2 \sin^2 \frac{lj\tau}{2}  + 4 \pi\mathrm{Re} (\xi_k^2) \sin^2 \frac{kj\tau}{2}\\
    &+ 8\pi \sum_{\substack{m\ge 1\\ k-m,\,k+m \in \mathbb{Z}\setminus N\mathbb{Z}}} \mathrm{Re} (\xi_{k-m}\xi_{k+m}) \sin \frac{(k-m)j\tau}{2} \sin \frac{(k+m)j\tau}{2}.
\end{align*}

For later use, define
\begin{equation*}
    \phi_r :=\frac{1}{S_N} \sum_{j=1}^{N-1} \frac{\rho_{r,j}^2}{\rho_{k,j}^3}, \qquad r\in\mathbb{Z}.
\end{equation*}
Notice that
\begin{equation*}
    \phi_{-r}=\phi_r,\qquad \phi_r\geq0,\qquad \phi_k=1.
\end{equation*}
Also, from the expression for $R_{\omega,k}$,
\begin{equation*}
    \frac{1}{R_{\omega,k}^3} = \frac{2\delta^2}{S_N}.
\end{equation*}

\subsubsection{Second variation in the $z$-direction}
The second variation of $z$-direction is diagonalized in Fourier components.
We first consider variations in the $z$-direction.
Since
\begin{align*}
    D^2\mathcal{K}_\omega(q^{(k)})[\zeta,\zeta] &= 2\pi \sum_{l\in\mathbb{Z}\setminus N\mathbb{Z}}
    l^2|\zeta_l|^2,\\
    D^2\mathcal{U}(q^{(k)})[\zeta,\zeta] &=-\frac{\pi}{R_{\omega,k}^3} \sum_{l\in\mathbb{Z}\setminus N\mathbb{Z}} \left( \sum_{j=1}^{N-1} \frac{\rho_{l,j}^2}{\rho_{k,j}^3} \right)|\zeta_l|^2\\
    &=-2\pi\delta^2 \sum_{l\in\mathbb{Z}\setminus N\mathbb{Z}} \phi_l|\zeta_l|^2,
\end{align*}
we have
\begin{equation*}
    D^2\mathcal{A}_\omega(q^{(k)})[\zeta,\zeta]
    =2\pi
    \sum_{l\in\mathbb{Z}\setminus N\mathbb{Z}}
    (l^2-\delta^2\phi_l)|\zeta_l|^2.
\end{equation*}
For any positive integer $l$, we have
\begin{align*}
    \rho_{l,j}  = |1 - e^{ijl\tau}| \leq |1-e^{ij\tau}| \sum_{r=0}^{l-1} |e^{ij\tau}|^r \leq |l| \rho_{1,j}.
\end{align*}
Hence
\begin{align*}
    l^2 - \delta^2 \phi_l = l^2 - \delta^2 \frac{1}{S_N} \sum_{j=1}^{N-1}\frac{\rho_{l,j}^2}{\rho_{k,j}^3} \geq l^2 - \delta^2 \frac{1}{S_N} \sum_{j=1}^{N-1}\frac{l^2 \rho_{1,j}^2}{\rho_{k,j}^3} = l^2 (1 - \delta^2 \phi_1).
\end{align*}
Since $\rho_{-l,j}=\rho_{l,j}$, the estimate also holds for negative integers $l$.
Therefore, it follows that the second variation in the $z$-direction is positive definite if
\begin{equation}\label{eq:z-minimality}
    1 - \delta^2\phi_1 > 0.
\end{equation}
\subsubsection{Second variation in the $xy$-plane}
We next consider variations in the $xy$-plane.
The kinetic part is diagonal in the Fourier basis:
\begin{equation*}
    D^2\mathcal{K}_\omega(q^{(k)})[\xi,\xi]
    =2\pi
    \sum_{l\in\mathbb{Z}\setminus N\mathbb{Z}}
    (l-\omega)^2|\xi_l|^2.
\end{equation*}
The potential part, 
\begin{align*}
    D^2 \mathcal{U}(q^{(k)})[\xi, \xi] &= \frac{1}{2R_{\omega,k}^3} \sum_{j=1}^{N-1} \frac{1}{\rho_{k,j}^3} \Bigg( \int_0^{2\pi} \left( 3 \langle e_{k,j}(t),\Delta_j \xi(t) \rangle^2 \right) \,dt - 2\pi \sum_{l \in \mathbb{Z} \setminus N\mathbb{Z}} \rho_{l,j}^2 |\xi_l|^2 \Bigg).  
\end{align*}
and
\begin{align*}
    &\int_0^{2\pi}
    \langle e_{k,j}(t),\Delta_j\xi(t)\rangle^2\,dt\\
    =& 4 \pi  \sum_{l \in \mathbb{Z} \setminus N\mathbb{Z}} |\xi_{l}|^2 \sin^2 \frac{lj\tau}{2}  + 4 \pi\mathrm{Re} (\xi_k^2) \sin^2 \frac{kj\tau}{2}\\
    &+ 8\pi \sum_{\substack{m\ge 1\\ k-m,\,k+m \in \mathbb{Z}\setminus N\mathbb{Z}}} \mathrm{Re} (\xi_{k-m}\xi_{k+m}) \sin \frac{(k-m)j\tau}{2} \sin \frac{(k+m)j\tau}{2}.
\end{align*}
Thus the second variation in the $xy$-plane
decomposes into the contribution of the $k$-th
Fourier mode and blocks coupling the
$(k-m)$-th and $(k+m)$-th modes.

Firstly, we consider the $k$-th Fourier mode.
For $a , b \in \mathbb{R}$, a direct computation gives
\begin{align*}
    D^2 \mathcal{A}_\omega (q^{(k)}) [(a + bi)e^{ikt}, (a + bi) e^{ikt}] &= 6 \pi \delta^2 a^2.
\end{align*}
The radial variation corresponds to $a$ and has strictly positive second variation.
On the other hand, $b$ corresponds to the variation tangent to the circular trajectory, generated by time translations, and the second variation vanishes.

Next, we consider blocks coupling the $(k-m)$-th and $(k+m)$-th modes.
By the above calculation, we have
\begin{align*}
    &D^2\mathcal A_\omega (q^{(k)})
    \left[
    \xi_{k-m} e^{i(k-m)t}+\xi_{k+m} e^{i(k+m)t},
    \xi_{k-m} e^{i(k-m)t}+\xi_{k+m} e^{i(k+m)t}
    \right] \\
    &= 2\pi \Bigg[ \Bigg\{ (m + \delta)^2 + \frac{2\delta^2}{S_N} \sum_{j=1}^{N-1} \frac{\sin^2 \frac{(k-m)j\tau}{2}}{\rho_{k,j}^3}\Bigg\}|\xi_{k-m}|^2
    \quad + \Bigg\{ (m-\delta)^2 + \frac{2\delta^2}{S_N} \sum_{j=1}^{N-1} \frac{\sin^2 \frac{(k+m)j\tau}{2}}{\rho_{k,j}^3}\Bigg\}|\xi_{k+m}|^2\\
    &+\quad \frac{12\delta^2}{S_N} \sum_{j=1}^{N-1} \frac{\sin \frac{(k-m)j\tau}{2} \sin \frac{(k+m)j\tau}{2}}{\rho_{k,j}^3} \mathrm{Re}(\xi_{k-m} \xi_{k+m}) \Bigg]\\
    &=: 2 \pi (A_m |\xi_{k-m}|^2 + B_m |\xi_{k+m}|^2 + 2C_m \mathrm{Re}(\xi_{k-m} \xi_{k+m})),
\end{align*}
where
\begin{align*}
    A_m &= (m+\delta)^2 + \frac{2\delta^2}{S_N} \sum_{j=1}^{N-1} \frac{\sin^2 \frac{(k-m)j\tau}{2}}{\rho_{k,j}^3}\\
    B_m &= (m-\delta)^2 + \frac{2\delta^2}{S_N} \sum_{j=1}^{N-1} \frac{\sin^2 \frac{(k+m)j\tau}{2}}{\rho_{k,j}^3}\\
    C_m &= \frac{6\delta^2}{S_N} \sum_{j=1}^{N-1} \frac{\sin \frac{(k-m)j\tau}{2} \sin \frac{(k+m)j\tau}{2}}{\rho_{k,j}^3}.
\end{align*}

Using the definition of $\phi_r$, we have
\begin{equation*}
    A_m=(m+\delta)^2+\frac{\delta^2}{2}\phi_{k-m},
    \qquad
    B_m=(m-\delta)^2+\frac{\delta^2}{2}\phi_{k+m}.
\end{equation*}
Moreover,
\begin{align*}
    C_m
    &=\frac{6\delta^2}{S_N}\sum_{j=1}^{N-1} \frac{\sin \frac{(k-m)j\tau}{2} \sin \frac{(k+m)j\tau}{2}}{\rho_{k,j}^3}
    = \frac{3\delta^2}{S_N}\sum_{j=1}^{N-1} \frac{\cos( mj\tau)-  \cos (kj\tau)}{\rho_{k,j}^3}\\
    &= \frac{3\delta^2}{S_N} \sum_{j=1}^{N-1} \frac{2\sin^2 \frac{kj\tau}{2} - 2\sin^2 \frac{mj\tau}{2} }{\rho_{k,j}^3}
    = \frac{3\delta^2}{2S_N} \sum_{j=1}^{N-1} \frac{\rho_{k,j}^2 - \rho_{m,j}^2}{\rho_{k,j}^3} \\
    &= \frac{3\delta^2}{2}(1 - \phi_m).
\end{align*}

Since $A_m,B_m>0$, the quadratic form associated with this block is positive definite if
\begin{equation*}
    A_mB_m-C_m^2>0.
\end{equation*}

We obtain
\begin{align*}
    &A_mB_m-C_m^2\\ 
    = &\left( (m+\delta)^2+\frac{\delta^2}{2}\phi_{k-m} \right) \left( (m-\delta)^2+\frac{\delta^2}{2}\phi_{k+m} \right) - \frac{9\delta^4}{4}(1-\phi_m)^2\\
    =& (m^2-\delta^2)^2 +\frac{\delta^2}{2}(\phi_{k-m}(m-\delta)^2 + \phi_{k+m}(m+\delta)^2 ) + \frac{\delta^4}{4} \phi_{k-m}\phi_{k+m} - \frac{9\delta^4}{4} (1-\phi_m)^2\\
    \geq & (m^2-\delta^2)^2 + \delta^2|m^2-\delta^2|\sqrt{\phi_{k-m}\phi_{k+m}} + \frac{\delta^4}{4} \phi_{k-m}\phi_{k+m} - \frac{9\delta^4}{4} (1-\phi_m)^2.
\end{align*}
By the Cauchy-Schwarz inequality, we have
\begin{align*}
    \phi_{k-m}\phi_{k+m} &= \left(\frac{1}{S_N} \sum_{j=1}^{N-1}\frac{\rho_{k-m,j}^2}{\rho_{k,j}^3} \right) \left(\frac{1}{S_N}\sum_{j=1}^{N-1}\frac{\rho_{k+m,j}^2}{\rho_{k,j}^3}\right)\\
    &\geq \frac{1}{S_N^2} \left(\sum_{j=1}^{N-1} \frac{\rho_{k-m,j} \rho_{k+m,j}}{\rho_{k,j}^3} \right)^2
    = \frac{1}{S_N^2} \left(\sum_{j=1}^{N-1} \frac{|\rho_{k,j}^2 - \rho_{m,j}^2|}{\rho_{k,j}^3} \right)^2\\
    &\geq (1 - \phi_m)^2
\end{align*}
and then
\begin{align*}
    A_mB_m-C_m^2 &\geq (m^2 - \delta^2)^2 + \delta^2|m^2 - \delta^2||1-\phi_m| -2\delta^4 (1-\phi_m)^2\\
    &= \left(|m^2-\delta^2| + 2\delta^2 |1-\phi_m| \right) \left( |m^2-\delta^2| - \delta^2|1-\phi_m| \right).
\end{align*}

Now, we assume \eqref{eq:z-minimality}.
Then, we obtain $|\delta|\leq1$.
Indeed, by H\"older's inequality, we have
\begin{equation*}
    S_N = \sum_{j=1}^{N-1} \frac{1}{\rho_{k,j}} = \sum_{j=1}^{N-1} \left(\frac{\rho_{1,j}^2}{\rho_{k,j}^3}\right)^{1/3} \left(\frac{1}{\rho_{1,j}} \right)^{2/3} \leq  \left( \sum_{j=1}^{N-1}\frac{\rho_{1,j}^2}{\rho_{k,j}^3}\right)^{1/3}\left( \sum_{j=1}^{N-1} \frac{1}{\rho_{1,j}} \right)^{2/3} = S_N \phi_1^{1/3}
\end{equation*}
and hence $\phi_1\geq 1$.

If $\phi_m \geq 1$, then $m \not \in N \mathbb{Z}$.
Thus,
\begin{align*}
    |m^2 - \delta^2| - \delta^2 |1 - \phi_m| &= m^2 - \delta^2 - \delta^2 \phi_m + \delta^2 = m^2 - \delta^2 \phi_m \geq m^2(1-\delta^2\phi_1) >0.
\end{align*}

If $0\leq\phi_m< 1$, then $m\geq2$.
Thus,
\begin{align*}
    |m^2 - \delta^2| - \delta^2 |1 - \phi_m| &= m^2 - \delta^2 + \delta^2 \phi_m - \delta^2 \geq m^2 - 2\geq \frac{m^2}{2}.
\end{align*}
The above estimates also yield the uniformly positive definiteness.
Therefore, the circular solution is a strict local minimizer modulo rotations.

\subsection{Proof of Corollary \ref{cor:half-angular}}

It suffices to verify that \eqref{eq:local-min} holds for $l=(N\pm1)/2$ and $|\delta|=1/2$.
Since
\begin{equation*}
    \left|\sin\frac{(N-1)j\pi}{2N}\right| = \left| \sin\frac{(N+1)j\pi}{2N} \right|,
\end{equation*}
it is enough to consider $l=(N-1)/2$.

Since $N$ is odd, multiplication by $2$ permutes the nonzero residue classes modulo $N$. 
Thus, setting $j\equiv2m\pmod N$, we obtain
\begin{align*}
    \sum_{j=1}^{N-1} \frac{\sin^2(j\tau/2)} {2|\sin(lj\tau/2)|^3}
    &= \sum_{m=1}^{N-1} \frac{\sin^2(2m\pi/N)} {2|\sin((N-1)m\pi/N)|^3}\\
    &= 2\sum_{m=1}^{N-1} \frac{\cos^2(m\pi/N)} {\sin(m\pi/N)}\\
    &= 2\sum_{m=1}^{N-1} \left( \frac{1}{\sin(m\pi/N)} -\sin\frac{m\pi}{N} \right)\\
    &= 2\left( 2S_N-\cot\frac{\pi}{2N} \right),
\end{align*}
where we used
\begin{equation*}
    \sum_{m=1}^{N-1} \sin\frac{m\pi}{N} = \cot\frac{\pi}{2N}.
\end{equation*}

Consequently, for $\delta=1/2$,
\begin{align*}
    \frac{\delta^2}{S_N} \sum_{j=1}^{N-1} \frac{\sin^2(j\tau/2)} {2|\sin(lj\tau/2)|^3} &= \frac14\left( 4-\frac{2}{ S_N\tan(\pi/(2N))} \right)\\
    &= 1-\frac{1}{ 2S_N\tan(\pi/(2N))}<1.
\end{align*}
Therefore, condition \eqref{eq:local-min} holds for both $l=(N-1)/2$ and $l=(N+1)/2$.

\section*{Declarations}

\subsection*{Data Availability}
The numerical data used in this study are available from the author upon reasonable request.

\subsection*{Funding}
No funding was received for conducting this study.

\bibliography{list}
\bibliographystyle{abbrv}

\end{document}